\documentclass[12pt]{article}
\usepackage{amsmath}
\usepackage{amssymb}
\usepackage{mathtools}
\usepackage{amsthm}

\usepackage{enumitem}

\newcommand{\dt}{\partial_t}
\newcommand{\dx}{\partial_x}

\newcommand{\norm}[2]{\Vert #1 \Vert_{#2}}

\newcommand{\mrm}[1]{\mathrm{#1}}

\newtheorem{theorem}{Theorem}
\newtheorem{lemma}{Lemma}
\newtheorem{proposition}{Proposition}

\newtheorem{remark}{Remark}

\numberwithin{equation}{section}

\title{Expanding and non-expanding self-similar solutions to viscous pressureless flows in one space dimension with degenerate viscosity and free boundary}
\author{Xin Liu\footnote{Texas A\&M University, College Station, TX. xliu23@tamu.edu}}

\begin{document}

\maketitle

\begin{abstract}
    We establish the global stability of the expanding and non-expanding self-similar flows for the free boundary problem of the pressureless flow with density dependent viscosity in one spatial dimension. We consider the flow with the density continuously connecting to vacuum. For the expanding flow, the self-similar trajectory is concave with respect to time, in contrast to the pressure-dominant flow in the literature. This allows a growing mode for an initial time layer. Our analysis is able to estimate the stability beyond this initial layer and show that the initial growing mode does not affect the long time stability once the flow evolves beyond the initial layer. For the non-expanding flow, the finitely evolving domain does not allow the dispersion as in the expanding flow. Instead, the viscosity is enough to maintain the stability of the self-similar flow. This work is the second part of the one dimensional study of viscous pressureless flow connecting continuously to vacuum initiated in \lbrack{\it Liu, Viscous pressureless flows with free boundary in one space dimension: The constant viscosity case, JMAA, 2027}\rbrack. 


    
\end{abstract}

\section{Introduction}
\label{sec:intro}

Let $ \rho $ be the flow density, and $ u $ be the flow velocity. The viscous pressureless flow in one space dimension is governed by
\begin{subequations}\label{sys:pressureless-flows}
	\begin{gather}
		\label{eq:continuity} \partial_t \rho + \partial_y (\rho u) = 0, \\
		\label{eq:momentum} \partial_t(\rho u) + \partial_y (\rho u^2) = \partial_y (\mu(\rho) \partial_y u).
	\end{gather}
	Here $ \mu = \mu(\rho) \geq 0 $ is the viscosity coefficient, given by $ \mu(\rho) := \rho^\alpha $ for some $ \alpha > 0 $.

	We consider the flow in a simply connected, evolving domain, where the domain boundary moves together with the flow without surface stress. That is
	\begin{align}
		\text{domain of the flow:}             & \quad  \Omega(t) = (a(t), b(t)), \label{def:domain}                                    \\
		\text{evolution of the boundary:}      & \quad  \dot a(t) = u(a(t), t), \quad \dot b(t) = u(b(t),t), \label{bc:moving-boundary} \\
		\text{stress free boundary condition:} & \quad \mu(\rho) \partial_y u\vert_{y = a(t), b(t)} = 0. \label{bc:stress-free}
	\end{align}

\end{subequations}

\subsection{Lagrangian formulation}
\label{subsec:lagrangian_formulation}

Next, we write system \eqref{sys:pressureless-flows} in the Lagrangian coordinates. Without loss of generality, assume that $ \Omega(0) = (-1,1) $. Let $ y = \eta(x,t) $ satisfy
\begin{equation}\label{def:lagrangian}
	\partial_t \eta(x,t) = u(y,t) = u(\eta(x,t),t), \qquad \eta(x,0) = x \in (-1,1).
\end{equation}
Meanwhile, write the density and the velocity in the Lagrangian coordinates $ (x,t) $ by
\begin{equation}\label{def:lg-variables}
	f(x,t) := \rho(\eta(x,t),t), \qquad v (x,t) := u(\eta(x,t),t).
\end{equation}
Then it is easy to verify from \eqref{eq:continuity} and \eqref{def:lagrangian} that, for some profile $ \rho_0 = \rho_0(x) $, $$ f(x,t) = \dfrac{\rho_0(x)}{\eta_x(x,t)} $$
and
$$ \mu(\rho) = \bigl(\frac{\rho_0}{\eta_x}\bigr)^\alpha. $$

Therefore, system \eqref{sys:pressureless-flows} can be written in the Lagrangian coordinates as
\begin{subequations}\label{sys:plf-lg}
	\begin{gather}
		\rho_0 \dt v - \bigl( \dfrac{\rho_0^\alpha v_x}{\eta_x^{\alpha+1}}\bigr)_x = 0, \label{eq:plf-lg} \\
		\dt \eta = v, \\
		\rho_0^\alpha \dx v\vert_{x=-1,1} = 0. \label{bc:sf-lg}
	\end{gather}
\end{subequations}

\subsection{Self-similar solutions}
\label{subsec:self-similar-sol}

In this section, we consider a solution to \eqref{eq:plf-lg} of the form
\begin{equation}\label{dd-vis:001}
	\eta(x,t) = x \sigma(t), \qquad \sigma(0) = 1.
\end{equation}
Then \eqref{eq:plf-lg} is reduced to
\begin{equation}\label{dd-vis:002}
	x \rho_0 \sigma''(t) - (\rho_0^\alpha)_x \dfrac{\sigma'(t)}{\sigma^{\alpha+1}(t)} = 0.
\end{equation}

Without loss of generality,
consider
\begin{equation}\label{dd-vis:003}
	x\rho_0 = - \dfrac{1}{\alpha} (\rho_0^\alpha)_x. 
\end{equation}
Solving \eqref{dd-vis:003}, we have that
\begin{itemize}
	\item when $ \alpha > 1 $, $ (\alpha-1)(1-x^2)/2 = \rho_0^{\alpha-1}(x), x\in (-1,1) $;
	\item when $ \alpha = 1 $, $\rho_0 (x) = \rho_0(0) e^{-x^2/2}, x \in \mathbb R$;
	\item when $ 0 < \alpha < 1 $, $ \rho_0(x) = \dfrac{1}{[(1-\alpha)x^2/2 + \rho_0^{\alpha-1}(0)]^{1/(1-\alpha)}}, x \in \mathbb R$.
\end{itemize}
That is, only when $ \alpha > 1 $, there exist self-similar solutions to system \eqref{sys:plf-lg} (equivalently, system \eqref{sys:pressureless-flows}) with compact support of the form \eqref{dd-vis:001}, and therefore, a free boundary of the flow exists. Hereafter, we only consider the case when $ \alpha > 1 $.

\smallskip

Meanwhile, from \eqref{dd-vis:002} and \eqref{dd-vis:003}, one has that
\begin{equation}\label{dd-vis:004}
	\sigma''(t) - (\sigma^{-\alpha})'(t) = 0.
\end{equation}
Integrating \eqref{dd-vis:004} in time yields
\begin{equation}\label{dd-vis:005}
	\sigma'(t) = \sigma^{-\alpha}(t) + \sigma'(0) - \sigma^{-\alpha}(0), \qquad \text{with} \quad \sigma(0) = 1.
\end{equation}
Now, let
\begin{equation}\label{dd-vis:006}
	\Gamma := \sigma'(0) - \sigma^{-\alpha}(0).
\end{equation}
Then the initial value problem \eqref{dd-vis:005} has a unique global solution. In addition,
\begin{itemize}
	\item if $ \Gamma \geq 0 $, one can conclude from \eqref{dd-vis:005} that $ \lim_{t\rightarrow \infty} \sigma(t) = \infty $ and $ \lim_{t\rightarrow \infty} \sigma'(t) = \Gamma $. We refer these flows as the {\bf expanding flow}, corresponding to the self-similar solution with large energy; 
	\item if $ \Gamma < 0 $, one can conclude from \eqref{dd-vis:005} that $ \lim_{t\rightarrow \infty} \sigma(t) = (-\Gamma)^{-1/\alpha} \in (0,\infty) $ and $ \lim_{t\rightarrow \infty} \sigma'(t) = 0 $. We refer these flows as the {\bf non-expanding flow}, corresponding to the self-similar solution with small energy. 
\end{itemize}

\begin{remark}
	\label{rm:non-compact-solution}
	We remark that similar asymptotic behaviors can also be observed for the case $ \alpha \in (0,1] $ but the density $ \rho_0 $ will not have compact support (but still finite total mass). These are left for future study. 
\end{remark}

\begin{remark}
	\label{rm:concave-trajectory}
	From \eqref{dd-vis:004}, one has that $ \sigma'' = - \alpha \sigma^{-\alpha-1}\sigma' <0 $; that is $ \sigma = \sigma(t) $ is a concave function, while in the previous literature \cite{hadvzicExpandingLargeGlobal2018}, it is convex. This is caused by the viscosity effect and is the main difficulty of this work. See the discussion at \eqref{eq:initial-layer}--\eqref{sol:positive-lambda}, below. 
\end{remark}


The goal of this paper is to answer the following question:
\begin{center}
	Are the self-similar solutions stable with respect to small perturbation?
\end{center}

\subsection{Literature and background}
\label{subsec:literature}

The pressureless flow system \eqref{sys:pressureless-flows} is used to describe the dynamics of sticky particles \cite{bouchutZeroPressureGas1994,brenierStickyParticlesScalar1998}, where particles stick to each other with the same terminal velocity after collision. It can be used in astrophysics to model the mass distribution of large scale structures of the galaxy \cite{vergassolaBurgersEquationDevils1994,zeldovichGravitationalInstabilityApproximate1970}. It is also related to the modeling of traffic flow \cite{zatorskaRecentAdvancesAnalysis2025}. We direct readers to our previous work for more details and background on the inviscid pressureless flow \cite{liuViscousPressurelessFlows2027}, including the $\delta$-shock, existence of weak solutions, non-uniqueness of (very) weak solutions, etc. 

\smallskip 

The study of expanding solutions for isentropic compressible Euler flow can be propably dated back to \cite{serreExpansionCompressibleGas2015,siderisSpreadingFreeBoundary2014}, where the authors demonstrated that for the isentropic compressible Euler equations, thanks to the effect of the pressure, the flow domain will expand in time provided that no shock appears. Later in \cite{siderisGlobalExistenceAsymptotic2017}, a class of such solutions was constructed by reducing the affine dynamics to a globally solvable Hamiltonian system of ODEs. Nothing that the present of pressure is important for the existence of these solutions. Physically speaking, since the pressure is constantly pushing the flow boundary outwards, the flow will always expand to fill the whole space asymptotically provided no other effect is stopping it. 

The nonlinear stability of these expanding solutions was developped in \cite{hadzicExpandingLargeGlobal2018,shkollerGlobalExistenceNearAffine2019}. In these study, the effect of the pressure ensures that the flow trajectory remains a convex function in time, i.e., acceleration is always pointing towards the expanding direction. This ensures that the perturbation equations have the positive definite coefficient in the zero order terms (for instance, $\delta \Lambda \eta $ in (2.35) in \cite{hadzicExpandingLargeGlobal2017}). In particular, this ensures that an initial growing mode does not exist (see the discussion at \eqref{eq:initial-layer}, below). Such a feature is also required in the damped flow \cite{ZengHH2015a,zengAlmostGlobalSolutions2021,zengGlobalExistenceAsymptotic2026}. However, the viscosity has a completely opposite effect (as in Remark \ref{rm:concave-trajectory} and \eqref{eq:expanding-sol-ptbt-1}). This is one of the main reasons for the requirement of small viscosity in \cite{huExpandingSolutionsCompressible2026a}, where the effect of the pressure dominates the global dynamics and thus ensures the expanding of the domain. Interestingly, the expanding condition, even though not explicitly required, also appears in the study of the global well-posedness theory \cite{chenGlobalWellPosednessVacuum2026}.

\smallskip 

In this work, by investigating the pressureless flow with viscosity, we explore the technique of handling the effect of viscosity in the nonlinear setting. We believe our study will lead to the future study of the compressible Navier-Stokes system without restriction of the viscosity.

\subsection{Difficulty, strategy of proof, and main theorem}
\label{subsec:main-theorems}

In this work, our goal is to continuously investigate the effect of viscosity. In particular, by neglecting the pressure, the effect of the viscosity is dominating the dynamics of the flow and the momentum of the flow is only affected by the viscosity. This allows us to clearly isolate the effect of the viscosity, without the interference of any other effects including the pressure.

In our previous work \cite{liuViscousPressurelessFlows2027}, we have shown that constant viscosity provides constant strong viscous effect that will eventually stop the expanding of the flow domain regardless the size of the initial data. In particular, the free boundary problem of the pressureless flow with constant viscosity admits globally smooth solutions with compact terminal domain in one spatial dimension. In the same manuscript, we point out that the density-dependent viscosity will have very different effect in comparison to the constant viscosity. In particular, the terminal domain of the flow with density-dependent viscosity depends strongly on the initial data; see section \ref{subsec:self-similar-sol}, above.

\smallskip 

To investigate the global stability effect of the density-dependent viscosity for pressureless flow, this paper will explore the mathematical structures of the PDEs of the perturbation variables (see \eqref{eq:expanding-sol-ptbt} and \eqref{dd-vis:102}, below). 

For the expanding flow, the viscosity effect is manifested as the negative coefficient in the zero order term ($ (\frac{\varsigma'}{\varsigma})' \xi $ in \eqref{eq:401}, below). In particular, within a small initial time layer, the first three terms in \eqref{eq:401} are approximately equal to 
\begin{equation}
\label{eq:initial-layer}
    \partial_{\tau\tau} \xi + (1+\Gamma) \partial_\tau \xi - \alpha (1 + \Gamma ) \xi  = \text{nonlinear and higher-order terms},
\end{equation}
thanks to \eqref{ode:varsigma}. Thus by considering $ \xi_x = 0 $, it is reduced to a second order ODE, and 
the corresponding characteristic equation for the linearized equation is given by 
\begin{equation*}
    \lambda^2 + (1+\Gamma)\lambda - \alpha (1+\Gamma) = 0,
\end{equation*}
which admits a positive root 
\begin{equation}
\label{sol:positive-lambda}
    \lambda_+= \frac{\sqrt{(1+\Gamma)^2 + 4\alpha (1+\Gamma)} - \Gamma - 1}{2}>0 
\end{equation} for general $ \alpha > 1 $ and $ \Gamma > -1 $. This implies that for a small initial time layer a growing mode exists. Notice that the viscosity in general cannot remove this initial growing mode. However, thanks to the expanding dynamics of the solution, this term $ (\frac{\varsigma'}{\varsigma})' \xi $ is decaying as $ \tau \rightarrow \infty $; see \eqref{expanding-est-002}, below. Therefore, one should expect that the initial growing mode will vanish and should not affect the global stability once the flow can evolve past the initial time layer. This is achieved by integrating the PDE in time before establishing the analysis, therefore stepping over the initial time layer; see \eqref{eq:401-1}, below. The price to pay is that we need to handle an inhomogeneous PDE. However, thanks to the disspersion effect, manifested as $ \frac{\varsigma'}{\varsigma}\xi $ in \eqref{eq:401-1}, we will be able to control the inhomogeneous `forcing' ($ G_0 $ in \eqref{def:g-0}) globally in time. 

In addition, due to the density-dependency of the viscosity, the dissipation effect of the viscosity is getting weaker and weaker as the flow expands; see the third and the forth terms in \eqref{eq:401-1}. Thus, instead of providing strong stability as in the constant viscosity case, the viscosity term actually becomes a trouble term in the our stability analysis due to the nonlinearities. This difficulty is overcome via a proper weighted estimate, which captures the degenerate elliptic structure of the viscosity; see \eqref{eq:403}--\eqref{eq:404}. With the help of the dispersive effect, we are able to close the high order nonlinear estimates, and showing that the degenerate, weakening viscosity is not causing trouble for the stability. 

Meanwhile, for the non-expanding flow, different difficulty arises. While the dissipation effect of the viscosity remains the same for all time, the second order terms, when linearized, contain zero-order-in-time terms of the perturbation variable (second and third terms in \eqref{eq:ln-pl}, below). To be more precise, \eqref{eq:200} can be written as
\begin{equation}
\label{eq:ln-pl}
\begin{gathered}
\partial_{tt} \zeta + \frac{\alpha (\alpha+1)}{\alpha-1}\omega_0' \sigma^{-\alpha-2} \partial_t \sigma \zeta_x + (\alpha+1) \omega_0 \sigma^{-\alpha-2} \partial_t \sigma \zeta_{xx} \\ - \frac{\alpha}{\alpha-1} \omega_0' \sigma^{-\alpha-1} \partial_t \zeta_x - \omega_0 \sigma^{-\alpha-1} \partial_t \zeta_{xx} = \text{nonlinear terms}.
\end{gathered}
\end{equation}
These terms arise from the density-dependent viscosity, which make it difficult to find a proper weight for the nonlinear analysis, due to the space and time depending coefficients. We again resolve this problem by integrating the equation with respect to time first (see \eqref{eq:200-1}, below), which, as in the case of expanding flow, generates an inhomogeneous term on the right-hand side. However, thanks to the non-decaying dissipation effect, with proper weighted estimates, we are able to close the stability argument. 

\smallskip 

To conclude, our main theorem can be stated informally as follows:
\begin{theorem}
    \label{thm:main*2}Consider the self-similar solution of the form \eqref{dd-vis:001} to \eqref{sys:plf-lg}. The solution is reduced to an ODE \eqref{dd-vis:004}, and characterized by $ \Gamma $ in \eqref{dd-vis:006}, depending only on the initial data. 
    \begin{enumerate}
        \item The expanding self-similar solution with $ \Gamma > 0 $ is asymptotically stable with respect to small initial perturbation;
        \item The non-expanding self-similar solution with $ \Gamma < 0 $ is asymptotically stable with respect to small initial perturbation. 
    \end{enumerate}
    In particular, there exists an open set of initial date near each of the self-similar solutions, such that there exists global smooth solution to system \eqref{sys:plf-lg}.
\end{theorem}
\begin{remark}
    \label{rm:gamma=0} The critical case with $ \Gamma = 0 $ is not discussed in this work. However, one should expect it to be stable only with respect to expanding perturbation. Otherwise, it can be perturbed to a non-expanding solution by simply choosing the initial data with $ -1 \ll \Gamma < 0 $. 
\end{remark}

\begin{proof}
    The proof of the theorem is the consequence of Theorems \ref{thm:expanding-full}, \ref{thm:expanding-orbital-stability}, \ref{thm:a-priori-est-pl}, and \ref{thm:orbital-stability-pl}, below. 
\end{proof}

\smallskip 

The rest of this paper is organized as follows. In section \ref{sec:expanding-sol}, we focus on the stability of the expanding solution. In particular, the main energy estimates are established in section \ref{subsec:energy-est-expanding}. Section \ref{subsection:verify_ap-assumption_global_stability} is devoted to the embedding ineqaulity, which is the important ingredient in closing the estimate. In section \ref{subsection:orbital_ple}, we investigate the orbital stability. In section \ref{sec:non-expanding}, we establish the corresponding result for the non-expanding solution. Finally, the local well-posedness theory is sketched in section \ref{subsec:well-posed-pl}.

\section{Expanding self-similar solution}
\label{sec:expanding-sol}

\subsection{The perturbation formulation}
\label{subsec:perturbation-expanding}
Here, we focus on the case of expanding flow, i.e., $ \Gamma > 0 $ in \eqref{dd-vis:006}. We have the following asymptotic behavior of the expanding flow:
\begin{proposition}
	\label{prop:expanding-flow}
	Consider \eqref{dd-vis:005} with $ \Gamma > 0$ and $ \alpha > 1 $, where $ \Gamma $ is given by \eqref{dd-vis:006}. Then $ \sigma \in C^\infty(0,\infty) $ and for all $ t \in (0,\infty) $, and there exists a constant $ b > 0 $, depending on the initial data, such that,
	\begin{equation}
		\label{prop-expanding-est:001}
		\lim_{t\rightarrow \infty}\bigl\lbrack \sigma(t) - (\Gamma t + b ) \bigr\rbrack = 0 \qquad \text{and} \qquad \lim_{t\rightarrow \infty}\sigma'(t) = \Gamma.
	\end{equation}
\end{proposition}

\begin{proof}
	Since $ \Gamma > 0 $, it is easy to see from \eqref{dd-vis:005} that
	\begin{equation}
		\sigma'(t) > \Gamma > 0 \qquad \forall \ t  \geq 0.
	\end{equation}
	Therefore,
	\begin{equation}
		\lim_{t\rightarrow \infty} \sigma'(t) = \lim_{t\rightarrow \infty} (\sigma^{-\alpha}(t) + \Gamma) = \Gamma.
	\end{equation}
	Moreover, one can calculate that
	\begin{equation}
		0 \geq  \sigma''(t) =  - \alpha \sigma^{-\alpha-1} (t) \sigma'(t) \geq - \frac{C}{t^{\alpha+1}},
	\end{equation}
	for $ t \gg 1 $. Therefore, one has that, for some $ t^* \gg 1 $ and for all $ t > t^* $,
	\begin{equation}
		\begin{gathered}
			0 < \sigma(t) - \Gamma (t-t^*) - \sigma(t^*) = \int_{t^*}^{t} \bigl( \sigma'(s) - \Gamma \bigr) \,ds = - \int_{t^*}^t \int_s^\infty \sigma''(\tau) \,d\tau \,ds \\
			\leq \int_{t^*}^t \int_s^\infty \frac{C}{\tau^{\alpha+1}} \,d\tau\,ds = C \int_{t^*}^t \frac{1}{\alpha s^\alpha} \,ds \leq \frac{C}{\alpha(\alpha-1) (t^*)^{\alpha-1}} \\
		\end{gathered}
	\end{equation}
	since $ \alpha > 1 $. In particular,
	\begin{equation}
		\lim_{t\rightarrow\infty} \int_{t^*}^t(\sigma'(s) - \Gamma) \,ds < \infty.
	\end{equation}
	Thus, let
	\begin{equation}
		b:= \Gamma t^* + \sigma(t^*) + \lim_{t\rightarrow\infty} \int_{t^*}^t(\sigma'(s) - \Gamma) \,ds.
	\end{equation}
	This finishes the proof.
\end{proof}

Next, we will write the perturbation of system \eqref{sys:plf-lg} around the expanding self-similar solution $ \sigma = \sigma(t) $ for $ \Gamma > 0 $ and $  \alpha > 1 $. To be more precise, we consider the solution to system \eqref{sys:plf-lg} of the form
\begin{equation}
	\label{def:expanding_sol_ptbtn}
	\eta(x,t) = \sigma(t) (x + \xi(x,t)),
\end{equation}
where $ \sigma $ is the solution to \eqref{dd-vis:005} with $ \Gamma > 0 $ satisfying Proposition \ref{prop:expanding-flow}.Then $ \xi $ satisfies the following differential equaiton:
\begin{equation}
	\label{eq:expanding-sol-ptbt}
	\rho_0 \partial_{tt} (\sigma \xi) + \biggl\lbrace \frac{\rho_0^\alpha}{\alpha} \partial_t \bigl\lbrack \frac{1}{\lbrack \sigma (1+ \xi_x) \rbrack^\alpha} - \frac{1}{\sigma^\alpha} \bigr\rbrack \biggr\rbrace_x = 0.
\end{equation}
Moreover, we introduce the expanding time coordinate $ \tau = \tau(t) $ defined by
\begin{equation}
	\label{def:time-coordinates-expanding}
	\tau:= \int_0^t \frac{1}{\sigma(s)} \,ds.
\end{equation}
Let \begin{equation}\label{def:expanding_tau} \varsigma(\tau) = \varsigma(\tau(t)) := \sigma(t). \end{equation} Then from \eqref{dd-vis:005}, we have that
\begin{equation}
	\label{ode:varsigma}
	\frac{1}{\varsigma}\dfrac{d\varsigma}{d\tau} = \frac{\varsigma'}{\varsigma}= \varsigma^{-\alpha} + \Gamma, \qquad \text{with} \quad \varsigma(0) = 1.
\end{equation}
Thus one has that
\begin{equation}
	\label{expanding-est-002}
	\Gamma \leq \frac{\varsigma'}{\varsigma} \leq 1 + \Gamma, \qquad \varsigma \geq e^{\Gamma \tau} \geq 1, \qquad \forall \ \tau \in \lbrace 0,\infty). 
\end{equation}
Moreover,
the following change of the time coordinate holds:
\begin{equation}
	\begin{aligned}
		\sigma \partial_t & = \partial_\tau \qquad \text{and} \qquad & \sigma^2 \partial_{tt} & = \partial_{\tau\tau} - \frac{\varsigma'}{\varsigma} \partial_\tau = \partial_{\tau\tau} - (\varsigma^{-\alpha} + \Gamma) \partial_\tau.
	\end{aligned}
\end{equation}
Therefore, using $ \tau $ and $ \varsigma(\tau) $, \eqref{eq:expanding-sol-ptbt} can be wrtiten in the expanding time coordinate $ \tau $ as
\begin{equation}
	\label{eq:expanding-sol-ptbt-1}
	\begin{gathered}
		\rho_0\bigl\lbrack \partial_{\tau\tau} \xi + \frac{\varsigma'}{\varsigma}
		\partial_\tau \xi + (\frac{\varsigma'}{\varsigma})' \xi \bigr\rbrack \\
		+ \biggl\lbrace \frac{\rho_0^\alpha}{\alpha} \partial_\tau \bigl\lbrack \frac{1}{\lbrack \varsigma (1+\xi_x) \rbrack^\alpha} - \frac{1}{\varsigma^\alpha}  \bigr\rbrack \biggr\rbrace_x = 0.
	\end{gathered}
\end{equation}
Recalling that we assume that $ \rho_0 $ solves \eqref{dd-vis:003} for $ \alpha > 1 $, i.e.,
\begin{equation}
	\label{def:rho_0}
	\omega_0:= \rho_0^{\alpha - 1}(x) = \frac{(\alpha - 1)(1-x^2)}{2}, \qquad x \in (-1,1).
\end{equation}
In particular,
\begin{equation}
	\label{lnr:001}
	\omega_{0,xx} = (1-\alpha), \qquad
	\partial_x^l \omega_0 = 0 \qquad \forall \ l \geq 3.
\end{equation}
Furthermore, after dividing \eqref{eq:expanding-sol-ptbt-1} with $ \rho_0 $ and using \eqref{def:rho_0}, one can write down
\begin{equation}
	\label{eq:401}
	\begin{gathered}
		\partial_{\tau\tau} \xi + \frac{\varsigma'}{\varsigma}\partial_\tau \xi + (\frac{\varsigma'}{\varsigma})' \xi + \frac{\omega_0}{\alpha} \biggl\lbrack \frac{1}{\lbrack \varsigma (1+\xi_x) \rbrack^\alpha} - \frac{1}{\varsigma^\alpha} \biggr\rbrack_{x\tau} \\
		+ \frac{\omega_0'}{\alpha-1} \biggl\lbrack \frac{1}{\lbrack \varsigma (1+\xi_x) \rbrack^\alpha} - \frac{1}{\varsigma^\alpha} \biggr\rbrack_\tau = 0.
	\end{gathered}
\end{equation}

Notice that, unlike in the case of the compressible Euler equations as in \cite[(2.35)]{hadzicExpandingLargeGlobal2017}
the third term in \eqref{eq:401} is of the ``wrong'' sign as discussed in the introduction, above (see \eqref{eq:initial-layer}, above); at the same time, with careful investigation, the forth and the fifth terms in \eqref{eq:401} are also not dissipative with respect to $ \xi_\tau $. Both of these difficulties are due to the viscosity effect. 

To remedy this, we notice that one can directly integrate \eqref{eq:401} in $ \tau $ to obtain the following:
\begin{equation}
	\label{eq:401-1}
	\partial_{\tau} \xi + \frac{\varsigma'}{\varsigma} \xi  + \frac{\omega_0}{\alpha} \biggl\lbrack \frac{1}{\lbrack \varsigma (1+\xi_x) \rbrack^\alpha} - \frac{1}{\varsigma^\alpha} \biggr\rbrack_{x} 
		+ \frac{\omega_0'}{\alpha-1} \biggl\lbrack \frac{1}{\lbrack \varsigma (1+\xi_x) \rbrack^\alpha} - \frac{1}{\varsigma^\alpha} \biggr\rbrack = G_0,
\end{equation}
which is a degenerate, nonlinear parabolic type equation for $ \xi $. Here $ G_0 $ is given by the initial data as 
\begin{equation}
	\label{def:g-0}
	G_0:= \biggl\lbrace \partial_{\tau} \xi + \frac{\varsigma'}{\varsigma} \xi  + \frac{\omega_0}{\alpha} \biggl\lbrack \frac{1}{\lbrack \varsigma (1+\xi_x) \rbrack^\alpha} - \frac{1}{\varsigma^\alpha} \biggr\rbrack_{x} 
		+ \frac{\omega_0'}{\alpha-1} \biggl\lbrack \frac{1}{\lbrack \varsigma (1+\xi_x) \rbrack^\alpha} - \frac{1}{\varsigma^\alpha} \biggr\rbrack \biggr\rbrace_{\tau=0}.
\end{equation}

\subsection{Energy functionals}
\label{subsec:energy-functional-expanding}

In this section, we introduce the energy functional for $ \xi $ in \eqref{eq:401-1}.  Consider $ m \in \mathbb Z $ such that
\begin{equation}
	\label{pl-cnt-expanding:n}
	\lceil \frac{m}{2} \rceil \geq 4 + \frac{1}{\alpha-1} \qquad \text{and} \qquad m \geq 6 + \frac{1}{\alpha -1}.
\end{equation}
We introduce the following functionals
\begin{equation}
	\label{pl-ene-fun-expanding-1}
	\mathcal E_\mrm{ple}(\xi)(\tau):= \sum_{a=0}^{m} \mathcal E_{\mrm{ple},a}(\xi)(\tau) \qquad \text{and} \qquad \mathcal D_\mrm{ple}(\xi)(\tau):= \sum_{a=0}^{m}\mathcal D_{\mrm{ple},a}(\xi)(\tau), 
\end{equation}
with 
\begin{equation}
	\label{pl-ene-fun-expanding-2}
	\begin{aligned}
		\mathcal E_{\mrm{ple},a}(\xi)(\tau) &:= \frac{1}{2} \norm{\omega^{\frac{1}{2(\alpha-1)}+\frac{a}{2}} \partial_x^a \xi(\tau)}{L^2}^2  \qquad \text{and} \\
		\mathcal D_{\mrm{ple},a}(\xi)(\tau) &:= \frac{1}{2} \frac{\varsigma'}{ \varsigma}\norm{\omega_0^{\frac{1}{2(\alpha-1)}+\frac{a}{2}}\partial_x^a \xi(\tau)}{L^2}^2 + \frac{\varsigma^{-\alpha}}{2} \norm{\omega_0^{\frac{1}{2(\alpha-1)}+\frac{a+1}{2}}\partial_x^{a+1} \xi (\tau)}{L^2}^2 \\
		& \qquad  + \frac{1}{2}\bigl( \frac{(\alpha-1)a(a-1)}{2} + \alpha a \bigr) \varsigma^{-\alpha} \norm{\omega_0^{\frac{1}{2(\alpha-1)}+\frac{a}{2}} \partial_x^a \xi (\tau)\bigr\rbrack}{L^2}^2.
	\end{aligned}
\end{equation}

\subsection{Energy estimates}\label{subsec:energy-est-expanding}

To simplify the presentation, we make the following \textit{a priori} assumption: For some $ \varepsilon \in (0,1) $ small enough, 
\begin{equation}
	\label{apasmp-ple:001}
	\sup_{\substack{0\leq b \leq \lfloor \frac{m}{2} \rfloor,\\0 \leq \tau < \infty}} \norm{\omega_0^{\frac{b}{2}}\partial_x^{b+1}\xi(\tau)}{L^\infty} < \varepsilon.
\end{equation}

\smallskip

For $ a \in \mathbb N \cup \lbrace 0 \rbrace $, applying $ \partial_x^a $ to \eqref{eq:401-1} yields, thanks to \eqref{lnr:001},
\begin{equation}
	\label{eq:402}
	\begin{gathered}
		\partial_{\tau} \partial_x^a \xi + \frac{\varsigma'}{\varsigma} \partial_x^a \xi  
		+ \frac{1}{\alpha} \omega_0 \partial_{x}^{a+1} \biggl\lbrack \frac{1}{\lbrack \varsigma (1+\xi_x) \rbrack^\alpha} - \frac{1}{\varsigma^\alpha} \biggr\rbrack \\
		+ \bigl( \frac{a}{\alpha} + \frac{1}{\alpha -1 } \bigr) \omega_{0,x} \partial_x^a \biggl\lbrack \frac{1}{\lbrack \varsigma (1+\xi_x) \rbrack^\alpha} - \frac{1}{\varsigma^\alpha} \biggr\rbrack \\ + \bigl( - \frac{a(a-1)(\alpha-1)}{2\alpha} - a \bigr)  \partial_x^{a-1} \biggl\lbrack \frac{1}{\lbrack \varsigma (1+\xi_x) \rbrack^\alpha} - \frac{1}{\varsigma^\alpha} \biggr\rbrack  = \partial_x^a G_0.
	\end{gathered}
\end{equation}
Next, multiplying \eqref{eq:402} with $ \omega_0^{\frac{1}{\alpha-1}+a} $ and rearranging the resultant lead to
\begin{equation}
	\label{eq:403}
	\begin{gathered}
		\omega_0^{\frac{1}{\alpha - 1} + a} \partial_{\tau} \partial_x^a\xi + \frac{\varsigma'}{\varsigma} \omega_0^{\frac{1}{\alpha-1}+a} \partial_x^a \xi 
		+ \frac{1}{\alpha} \biggl\lbrack\omega_0^{\frac{1}{\alpha-1}+a + 1}\partial_x^a \biggl( \frac{1}{\lbrack \varsigma(1+\xi_x)\rbrack^\alpha} - \frac{1}{\varsigma^\alpha} \biggr) \biggr\rbrack_x \\
		+ \bigl( \frac{(1-\alpha)a(a-1)}{2\alpha} - a \bigr) \omega_0^{\frac{1}{\alpha - 1} + a} \partial_x^{a-1}  \biggl( \frac{1}{\lbrack \varsigma (1+\xi_x) \rbrack^\alpha} - \frac{1}{\varsigma^\alpha} \biggr) = \omega_0^{\frac{1}{\alpha -1 }+ a }\partial_x^a G_0 .
	\end{gathered}
\end{equation}
Taking the $ L^2 $-inner product of \eqref{eq:403} with $ \partial_x^a \xi $ and applying integration by parts yield
\begin{equation}
	\label{eq:404}
	\begin{gathered}
		\frac{1}{2}\dfrac{d}{dt}\norm{\omega_0^{\frac{1}{2(\alpha-1)}+\frac{a}{2}} \partial_x^a \xi }{L^2}^2 
		+ \frac{\varsigma'}{\varsigma} \norm{\omega_0^{\frac{1}{2(\alpha-1)}+\frac{a}{2}}\partial_x^a \xi}{L^2}^2
		\\
		+ \int \omega_0^{\frac{1}{\alpha-1} + a + 1} \partial_x^a \bigl\lbrack \frac{1-(1+\xi_x)^{-\alpha}}{\alpha \varsigma^\alpha} \bigr\rbrack  \partial_x^{a+1} \xi \,dx \\
		+ \bigl( \frac{(\alpha-1)a(a-1)}{2} + \alpha a \bigr) \int \omega_0^{\frac{1}{\alpha-1}+a} \partial_x^{a-1}  \bigl\lbrack \frac{1 - (1+\xi_x)^{-\alpha}}{\alpha \varsigma^\alpha} \bigr\rbrack  \partial_x^a \xi \,dx  \\
		=\int \omega_0^{\frac{1}{\alpha-1}+a} \partial_x^a G_0 \partial_x^a \xi \,dx.
	\end{gathered}
\end{equation}
Meanwhile, direct calculation shows that
\begin{equation}
	\label{eq:405}
	\begin{aligned}
		 & \partial_x^a \bigl\lbrack \frac{1-(1+\xi_x)^{-\alpha}}{\alpha \varsigma^\alpha} \bigr\rbrack = \frac{(1+\xi_x)^{-\alpha-1}}{\varsigma^\alpha}  \partial_{x}^{a+1} \xi \\
		 & \quad + \sum_{\substack{j = 1,2,\cdots,a-1,\\1\leq r \leq j}} \sum_{\substack{b_1 + b_2 + \cdots + b_r = j,\\ b_1,b_2,\cdots,b_r >0}} C_{\alpha,j,b_1,b_2,\cdots,b_r}\frac{(1+\xi_x)^{-\alpha-1-r}}{\varsigma^\alpha}\prod_{k=1}^{r}\partial_x^{b_k+1}\xi \partial_x^{a-j+1}\xi \\
		& =: \varsigma^{-\alpha} (1+\xi_x)^{-\alpha -1} \partial_x^{a+1}\xi - \varsigma^{-\alpha} B_{a}.
	\end{aligned}
\end{equation}
With similar notations and calculation, we write
\begin{equation}
	\label{eq:406}
	\begin{gathered}
	\partial_x^{a-1} \bigl\lbrack \frac{1-(1+\xi_x)^{-\alpha}}{\alpha\varsigma^\alpha} \bigr\rbrack =: \varsigma^{-\alpha}(1+\xi_x)^{-\alpha-1} \partial_x^{a} \xi - \varsigma^{-\alpha}B_{a-1}. 
\end{gathered}
\end{equation}
Thus one can rewrite \eqref{eq:404} as follows, recalling \eqref{pl-ene-fun-expanding-1}--\eqref{pl-ene-fun-expanding-2},
\begin{equation}
	\label{eq:407}
	\begin{gathered}
		\dfrac{d}{d\tau} \mathcal E_{\mrm{ple},a}(\xi) + 2 \mathcal D_{\mrm{ple},a}(\xi) = \varsigma^{-\alpha} \int \bigl\lbrack 1 - (1+\xi_x)^{-\alpha -1} \bigr\rbrack \omega_0^{\frac{1}{\alpha-1}+a+1} \vert \partial_x^{a+1}\xi \vert^2 \,dx\\
		+ \bigl( \frac{(\alpha-1)a(a-1)}{2} + \alpha a \bigr) \varsigma^{-\alpha} \int \bigl\lbrack 1 - (1+\xi_x)^{-\alpha-1} \bigr\rbrack \omega_0^{\frac{1}{\alpha-1} + a } \vert \partial_x^a \xi \vert^2 \,dx  \\
		+ \varsigma^{-\alpha} \int \omega_0^{\frac{1}{\alpha-1}+a+1} B_{a} \partial_x^{a+1} \xi \,dx \\
        + \bigl( \frac{(\alpha-1)a(a-1)}{2} + \alpha a \bigr) \varsigma^{-\alpha} \int \omega_0^{\frac{1}{\alpha-1}+a} B_{a-1} \partial_x^a \xi \,dx \\
		+ \int \omega_0^{\frac{1}{\alpha-1}+a} \partial_x^a G_0 \partial_x^a \xi \,dx  =: \sum_{j=1}^{5} \mathcal N_{a,j}. 
	\end{gathered}
\end{equation}
On the right hand side, $ \mathcal N_{a,1} $, $ \mathcal N_{a,2}$, and $ \mathcal N_{a,5} $ can be directly estimated by
\begin{equation}
	\label{eq:408}
	\mathcal N_{a,1}+ \mathcal N_{a,2} \lesssim \norm{\xi_x}{L^\infty} \mathcal D_{\mrm{ple},a} \lesssim \varepsilon \mathcal D_{\mrm{ple},a}(\xi), \quad \mathcal N_{a,5} \lesssim \norm{\omega_0^{\frac{1}{2(\alpha-1)}+\frac{a}{2}}\partial_x^a G_0}{L^2}\mathcal D_{\mrm{ple},a}^{1/2}(\xi),
\end{equation}
thanks to \eqref{expanding-est-002} and \eqref{apasmp-ple:001}. Meanwhile, applying H\"older's inequality in $ \mathcal N_{a,3} $ and $ \mathcal N_{a,4} $ leads to 
\begin{equation}
	\label{eq:409}
	\mathcal N_{a,3} + \mathcal N_{a,4} \lesssim \bigl(\varsigma^{-\frac{\alpha}{2}} \norm{\omega_0^{\frac{1}{2(\alpha-1)}+\frac{a+1}{2}}B_{a}}{L^2} + \varsigma^{-\frac{\alpha}{2}} \norm{\omega_0^{\frac{1}{2(\alpha-1)}+\frac{a}{2}}B_{a-1}}{L^2}  \bigr) \mathcal D_{\mrm{ple},a}^{1/2}(\xi).
\end{equation}

What remains is to estimate $ B_{a} $ and $ B_{a-1} $. From \eqref{eq:405}, one notice that, 
\begin{equation}
	\label{eq:410}
	\begin{aligned}
		& \vert \omega_0^{\frac{1}{2(\alpha-1)}+\frac{a+1}{2}} B_{a} \vert \lesssim 
		\sum_{\substack{b_0 + b_1 + \cdots + b_r =a, \\
		0< b_k \leq a-1, \ k = 0,1,2,\cdots,r, \\
		b_0 \geq b_k, \ \forall 1 \leq k \leq r}}  \prod_{k=1}^r \vert \omega_0^{\frac{b_k}{2}} \partial_x^{b_k + 1} \xi \vert \vert \omega_0^{\frac{1}{2(\alpha-1)}+\frac{b_0+1}{2}} \partial_x^{b_0+1} \xi \vert,
	\end{aligned}
\end{equation}
where we have used the fact $ \vert 1 + \xi_x \vert^{-1}<\infty $ thanks to \eqref{apasmp-ple:001}.
Notice that, since $ b_0 \geq b_k,\ \forall \ k = 1,2,\cdots, r $, and $ b_0 + b_1 + \cdots + b_r = a \leq m $, we have that $ \forall \ k = 1,2,\cdots,r $, 
\begin{equation*}
	b_k \leq \lfloor \frac{m}{2} \rfloor.
\end{equation*}
Hence one has that, thanks to \eqref{apasmp-ple:001},
\begin{equation}
	\label{eq:411}
		\varsigma^{-\frac \alpha 2} \norm{\omega_0^{\frac{1}{2(\alpha-1)}+\frac{a+1}{2}}B_{a}}{L^2} \lesssim 
		\sum_{\substack{\cdots \\
		b_k \leq \lfloor \frac{m}{2} \rfloor}} \prod_{k=1}^{r} \norm{\omega_0^{\frac{b_k}{2}}\partial_x^{b_k+1}\xi}{L^\infty} \mathcal D_{\mrm{ple},b_0}^{1/2}(\xi) \lesssim \varepsilon \sum_{j=0}^{a-1}\mathcal D_{\mrm{ple},j}^{1/2}(\xi).
\end{equation}
Similarly, one has that 
\begin{equation}
	\label{eq:412}
	\varsigma^{-\frac \alpha 2} \norm{\omega_0^{\frac{1}{2(\alpha-1)}+\frac{a}{2}}B_{a-1}}{L^2} \lesssim \varepsilon \sum_{j=0}^{a-1}\mathcal D_{\mrm{ple},j}^{1/2}(\xi).
\end{equation}

\smallskip 

In summary, from \eqref{eq:407}--\eqref{eq:412}, after applying Young's inequality, for $ \varepsilon \in (0,1) $ small enough, one can conclude that,
\begin{equation}
	\label{eq:413}
	\dfrac{d}{d\tau} \mathcal E_{\mrm{ple},a}(\xi) + \frac{3}{2} \mathcal D_{\mrm{ple},a}(\xi) \lesssim \norm{\omega_0^{\frac{1}{2(\alpha-1)}+\frac{a}{2}}\partial_x^a G_0}{L^2}^2 + \varepsilon^2 \sum_{j=0}^{a-1} \mathcal D_{\mrm{ple},j}(\xi).
\end{equation}
Summing \eqref{eq:413} over all $ 0 \leq a \leq m $ leads to, for $ \varepsilon $ small enough,  
\begin{equation}
	\label{ple:total-energy-ineq}
	\dfrac{d}{d\tau} \mathcal E_\mrm{ple}(\xi) +  \mathcal D_\mrm{ple}(\xi) \leq \mathcal G_m,
\end{equation}
with 
\begin{equation}
	\label{eq:414}
	\mathcal G_m \lesssim  \sum_{a=0}^{m} \norm{\omega_0^{\frac{1}{2(\alpha-1)}+\frac{a}{2}}\partial_x^a G_0}{L^2}^2.
\end{equation}
Furthermore, notice that
\begin{equation}
	\label{eq:415}
	\mathcal D_\mrm{ple}(\xi) \geq \frac{\varsigma'}{\varsigma} \mathcal E_\mrm{ple}(\xi).
\end{equation}
Thus, from \eqref{ple:total-energy-ineq}, one has that, for $ \forall \ \tau \geq 0 $, 
\begin{equation}
	\label{eq:416}
	\mathcal E_\mrm{ple}(\xi)(\tau) \leq \frac{\mathcal G_m \int_0^\tau \varsigma(s)\,ds + \mathcal E_\mrm{ple}(\xi)(0)}{\varsigma(\tau)} \lesssim \mathcal G_m + \mathcal E_\mrm{ple}(\xi)(0),
\end{equation}
thanks to 
\eqref{expanding-est-002}. Therefore, we have shown the follwing proposition:

\begin{proposition}
	\label{prop:ple_a-priori_estimate}
	Under the assumption \eqref{apasmp-ple:001}, let $ G_0 $ and $ \mathcal G_m $ be defined as in \eqref{def:g-0} and \eqref{eq:414}, which depend only on the initial data. Then the energy functional defined in \eqref{pl-ene-fun-expanding-1} and \eqref{pl-ene-fun-expanding-2} satisfies 
	\begin{equation}
		\label{propest:energy-functional}
		\sup_{0\leq \tau <\infty } \mathcal E_\mrm{ple}(\xi)(\tau) \leq C_m(\mathcal G_m + \mathcal E_\mrm{ple}(\xi)(0)),
	\end{equation}
	for some $ C_m \in (0,\infty) $ depending on $ m \in \mathbb N \cup \lbrace 0 \rbrace $ and independent of the initial data. 
\end{proposition}

\subsection{Verifying the \textit{a priori} assumption and global stability}
\label{subsection:verify_ap-assumption_global_stability}

In this section, we are ready to verify \eqref{apasmp-ple:001}. 

\smallskip

For $ 2 \leq b \leq \lfloor \frac{m}{2} \rfloor $, applying the Sobolev embedding $ H^1 \hookrightarrow L^\infty $ yields
\begin{equation}
	\label{hardyple:101}
	\norm{\omega_0^{\frac{b}{2}} \partial_x^{b+1} \xi }{L^\infty} \lesssim \norm{\omega_0^{\frac{b}{2}} \partial_x^{b+2} \xi }{L^2} + \norm{\omega_0^{\frac{b}{2}-1} \partial_x^{b+1} \xi }{L^2}.
\end{equation}
Thus applying Hardy's inequality repeatedly implies that
\begin{equation}
	\label{hardyple:102}
	\begin{aligned}
		\norm{\omega_0^{\frac{b}{2}} \partial_x^{b+1} \xi }{L^\infty} \lesssim \sum_{k=0}^{m - b - 1} \norm{\omega_0^{m - \frac{b}{2} -2} \partial_{x}^{b+1 + k} \xi}{L^2} \lesssim \mathcal E_{\mrm{ple}}^{1/2}(\xi),
	\end{aligned}
\end{equation}
provided that for $ 2 \leq b \leq \lfloor \frac{m}{2} \rfloor $,
\begin{equation}
	\label{ple-cnt:m-001}
	m - \frac{b}{2} - 2 \geq \frac{1}{2(\alpha-1)} + \frac{m}{2}, \qquad \text{or equivalently,}  \qquad \lceil \frac{m}{2} \rceil \geq 4 + \frac{1}{\alpha-1}.
\end{equation}

\smallskip

In addition, for $ b = 0, 1 $, similarly we have, thanks to $ H^1 \hookrightarrow L^\infty $,
\begin{equation}
	\label{hardyple:104}
	\norm{\omega_0^\frac{b}{2} \partial_x^{b+1} \xi}{L^\infty} \lesssim \norm{\partial_x^{b+1} \xi}{L^\infty} \lesssim \norm{\partial_x^{b+2} \xi}{L^2} + \norm{\partial_x^{b+1} \xi}{L^2}.
\end{equation}
Then applying Hardy's inequality repeatedly implies that
\begin{equation}
	\label{hardyple:105}
	\norm{\omega_0^\frac{b}{2} \partial_x^{b+1} \xi}{L^\infty} \lesssim \sum_{k=0}^{m-b-2}( \norm{\omega_0^{m-b-2} \partial_x^{b+2+k}\xi}{L^2} + \norm{\omega_0^{m-b-2}\partial_x^{b+1+k} \xi }{L^2}) \lesssim \mathcal E_\mrm{ple}^{1/2}(\xi),
\end{equation}
provided that for $ b = 0,1 $,
\begin{equation}
	\label{ple-cnt:m-002}
	m - b - 2 \geq \frac{1}{2(\alpha-1)} + \frac{m}{2}, \qquad \text{or equivalently}, \qquad m \geq 6 + \frac{1}{\alpha -1}.
\end{equation}
In particular, the requirements \eqref{ple-cnt:m-001} and \eqref{ple-cnt:m-002} lead to \eqref{pl-cnt-expanding:n}. We have shown the following proposition:
\begin{proposition}
	\label{prop:ple-a-priori-assumption} For any fixed $ \varepsilon \in (0,1) $, under the assumption \eqref{pl-cnt-expanding:n}, there exists a $ \varepsilon_e \in (0,1) $ small enough, such that if 
	\begin{equation}
		\label{propest:aspt-001}
		\sup_{0\leq \tau <\infty } \mathcal E_\mrm{ple}(\xi)(\tau) \leq C_m(\mathcal G_m + \mathcal E_\mrm{ple}(\xi)(0)) \leq C_m \varepsilon_e,
	\end{equation}
	then 
	\begin{equation}
		\label{propest:aspt-002}
		\sup_{\substack{0\leq b \leq \lfloor \frac{m}{2} \rfloor,\\0 \leq \tau < \infty}} \norm{\omega_0^{\frac{b}{2}}\partial_x^{b+1}\xi(\tau)}{L^\infty} < \varepsilon < 1.
	\end{equation}
\end{proposition}

Furthermore, following a standard continuity argument, we have shown the following global stability theorem for the expanding profile:
\begin{theorem}
	\label{thm:expanding-full}
	With the same notations as in Propositions \ref{prop:ple_a-priori_estimate} and \ref{prop:ple-a-priori-assumption}, assume that 
	\begin{equation}
		\label{thm-ple-initial}
		\mathcal G_m + \mathcal E_\mrm{ple}(\xi)(0) \leq \varepsilon_e,
	\end{equation}
	for some $ \varepsilon_e \in (0,1) $, where the left-hand side of \eqref{thm-ple-initial} depends only on the initial data explicitly. Then there exists a unique global smooth solution $ \xi $ to \eqref{eq:401-1}, satisfying the estimate \eqref{propest:aspt-001} and \eqref{propest:aspt-002}.
\end{theorem}

\begin{proof}
With Propositions \ref{prop:ple_a-priori_estimate} and \ref{prop:ple-a-priori-assumption}, we only need to verify the local well-posedness theory of \eqref{eq:401-1}. However, this is immediate from Proposition \ref{prop:lw}, below in Section \ref{subsec:well-posed-pl}, since \eqref{eq:401-1} is obtained from a change of coordinates and variables in system \eqref{sys:plf-lg}.
\end{proof}

\subsection{Orbital stability of expanding solutions}
\label{subsection:orbital_ple}

The goal of this section is to establish the decay of $ \partial_\tau \xi $ and thus the orbital stability of the expanding solutions. Throughout this section, we assume that $ \xi $ is the solution obtained from Theorem \ref{thm:expanding-full} and satisfies that for some $ \varepsilon \in (0,1) $, 
\begin{equation}
	\label{eq:418}
	\sup_{0\leq \tau<\infty} \biggl\lbrace \mathcal E_\mrm{ple}^{1/2}(\xi)(\tau) + \sum_{b=0}^{\lfloor \frac{m}{2} \rfloor} \norm{\omega_0^{\frac{b}{2}}\partial_x^{b+1}\xi(\tau)}{L^\infty} \biggr\rbrace  \lesssim \varepsilon.
\end{equation}

\smallskip 

Denote by 
\begin{equation}
	\label{eq:419}
	\xi_1(x,\tau):= \partial_\tau \xi (x,\tau).
\end{equation}
Recalling \eqref{eq:401}, or equivalently, taking $ \partial_\tau $ in \eqref{eq:403}, leads to 
\begin{equation}
	\label{eq:420}
	\begin{gathered}
		\omega_0^{\frac{1}{\alpha - 1} + a} \partial_{\tau} \partial_x^a \xi_1 + \frac{\varsigma'}{\varsigma} \omega_0^{\frac{1}{\alpha-1}+a} \partial_x^a \xi_1 
		+ \frac{1}{\alpha} \biggl\lbrack\omega_0^{\frac{1}{\alpha-1}+a + 1}\partial_x^a \partial_\tau \biggl( \frac{1}{\lbrack \varsigma(1+\xi_x)\rbrack^\alpha} - \frac{1}{\varsigma^\alpha} \biggr) \biggr\rbrack_{x} \\
		+ \bigl( \frac{(1-\alpha)a(a-1)}{2\alpha} - a \bigr) \omega_0^{\frac{1}{\alpha - 1} + a} \partial_x^{a-1}  \partial_\tau \biggl( \frac{1}{\lbrack \varsigma (1+\xi_x) \rbrack^\alpha} - \frac{1}{\varsigma^\alpha} \biggr) \\
		= - (\frac{\varsigma'}{\varsigma})' \omega_0^{\frac{1}{\alpha-1}+a} \partial_x^a \xi  .
	\end{gathered}
\end{equation}
Similarly as in \eqref{eq:404}, taking the $ L^2 $-inner product of \eqref{eq:420} with $ \partial_x^a \xi_1 $ and applying integration by parts yield, repeating the arguments from \eqref{eq:404}--\eqref{eq:407}, that
\begin{equation}
	\label{eq:421}
	\begin{gathered}
	\dfrac{d}{d\tau} \mathcal E_{\mrm{ple},a}(\xi_1) + 2 \mathcal D_{\mrm{ple},a}(\xi_1) = \varsigma^{-\alpha} \int \lbrack 1 - ( 1+ \xi_x)^{-\alpha-1} \rbrack \omega_0^{\frac{1}{\alpha-1}+a+1} \vert \partial_x^{a+1} \xi_1 \vert^2 \,dx \\
	+ (\frac{(\alpha-1)a(a-1)}{2} + \alpha a) \varsigma^{-\alpha} \int \lbrack 1 - ( 1+ \xi_x)^{-\alpha-1} \rbrack \omega_0^{\frac{1}{\alpha-1}+a} \vert \partial_x^{a} \xi_1 \vert^2 \,dx \\
	+ \int \omega_0^{\frac{1}{\alpha-1}+a+1} \bigl\lbrace \partial_\tau(\varsigma^{-\alpha}B_a) - \partial_\tau\lbrack \varsigma^{-\alpha}(1+\xi_x)^{-\alpha-1}\rbrack \partial_x^{a+1} \xi\bigr\rbrace \partial_x^{a+1} \xi_1 \,dx \\
	+ (\frac{(\alpha-1)a(a-1)}{2} + \alpha a) \int \omega_0^{\frac{1}{\alpha-1}+a} \bigl\lbrace \substack {\partial_\tau(\varsigma^{-\alpha}B_{a-1}) \\ - \partial_\tau\lbrack \varsigma^{-\alpha}(1+\xi_x)^{-\alpha-1}\rbrack \partial_x^{a} \xi} \bigr\rbrace \partial_x^{a} \xi_1  \,dx \\
	- (\frac{\varsigma'}{\varsigma})' \int \omega_0^{\frac{1}{\alpha-1}+a} \partial_x^a \xi \partial_x^a \xi_1 \,dx =: \sum_{j=6}^{10} \mathcal N_{a, j}.
	\end{gathered}
\end{equation}

On the right hand side, $ \mathcal N_{a,6} $, $ \mathcal N_{a,7} $, and $ \mathcal N_{a,10} $ can be directly estimated by 
\begin{equation}
	\label{eq:422}
	\begin{gathered}
		\mathcal N_{a,6} + \mathcal N_{a,7} \lesssim \norm{\xi_x}{L^\infty} \mathcal D_{\mrm{ple},a}(\xi_1) \lesssim \varepsilon \mathcal D_{\mrm{ple},a}(\xi_1), \\
        \mathcal N_{a, 10} \lesssim \varsigma^{-\alpha} \mathcal E_{\mrm{ple},a}^{1/2}(\xi) \mathcal D_{\mrm{ple},a}^{1/2}(\xi_1),
	\end{gathered}
\end{equation}
thanks to \eqref{eq:418}. 

At the same time, $ \mathcal N_{a,8} $ and $ \mathcal N_{a,9} $ can be estimated by 
\begin{equation}
	\label{eq:423}
	\begin{gathered}
	\mathcal N_{a,8} + \mathcal N_{a,9} \lesssim \norm{\omega_0^{\frac{1}{2(\alpha-1)} + \frac{a+1}{2}} \bigl\lbrace \substack{\varsigma^{\frac{\alpha}{2}} \partial_\tau (\varsigma^{-\alpha}B_a) \\ - \varsigma^{\frac{\alpha}{2}} \partial_\tau\lbrack \varsigma^{-\alpha} (1+\xi_x)^{-\alpha-1}\rbrack \partial_x^{a+1} \xi} \bigr\rbrace}{L^2} \mathcal D_{\mrm{ple},a}^{1/2}(\xi_1) \\
	 + \norm{\omega_0^{\frac{1}{2(\alpha-1)} + \frac{a}{2}} \bigl\lbrace \substack{\varsigma^{\frac{\alpha}{2}} \partial_\tau (\varsigma^{-\alpha}B_{a-1}) \\ - \varsigma^{\frac{\alpha}{2}}\partial_\tau\lbrack \varsigma^{-\alpha} (1+\xi_x)^{-\alpha-1}\rbrack \partial_x^{a} \xi} \bigr\rbrace}{L^2} \mathcal D_{\mrm{ple},a}^{1/2}(\xi_1). 
\end{gathered}
\end{equation}
It is easy to see that, thanks to \eqref{expanding-est-002} and \eqref{eq:418}, for $ 0 \leq a \leq m - 1 $, 
\begin{equation}
	\label{eq:424}
	\begin{gathered}
		\norm{\omega_0^{\frac{1}{2(\alpha-1)} + \frac{a+1}{2}} \bigl\lbrace \substack{\varsigma^{\frac{\alpha}{2}} \partial_\tau (\varsigma^{-\alpha}B_a) \\ - \varsigma^{\frac{\alpha}{2}} \partial_\tau\lbrack \varsigma^{-\alpha} (1+\xi_x)^{-\alpha-1}\rbrack \partial_x^{a+1} \xi} \bigr\rbrace}{L^2} \lesssim \varsigma^{-\frac{\alpha}{2}}\norm{\omega_0^{\frac{1}{2(\alpha-1)}+\frac{a+1}{2}}\partial_\tau B_a}{L^2} \\
		+ \varsigma^{-\frac{\alpha}{2}} \norm{\omega_0^{\frac{1}{2(\alpha-1)}+\frac{a+1}{2}}B_a}{L^2} + \varsigma^{-\frac{\alpha}{2}} (1+\norm{\partial_\tau \xi_x}{L^\infty}) \norm{\omega_0^{\frac{1}{2(\alpha-1)}+\frac{a+1}{2}} \partial_x^{a+1} \xi }{L^2} \\
		\lesssim \varsigma^{-\frac{\alpha}{2}}\norm{\omega_0^{\frac{1}{2(\alpha-1)}+\frac{a+1}{2}}\partial_\tau B_a}{L^2} + \varsigma^{-\frac{\alpha}{2}} (1 + \norm{\partial_\tau \xi_x}{L^\infty}) \sum_{j=0}^{a+1} \mathcal E_{\mrm{ple},{j}}^{1/2}(\xi), 
	\end{gathered}
\end{equation}
where we have applied the estimate \eqref{eq:410}.
Similarly, one has that 
\begin{equation}
	\label{eq:425}
	\begin{gathered}
		\norm{\omega_0^{\frac{1}{2(\alpha-1)} + \frac{a}{2}} \bigl\lbrace \substack{\varsigma^{\frac{\alpha}{2}} \partial_\tau (\varsigma^{-\alpha}B_{a-1}) \\ - \varsigma^{\frac{\alpha}{2}}\partial_\tau\lbrack \varsigma^{-\alpha} (1+\xi_x)^{-\alpha-1}\rbrack \partial_x^{a} \xi} \bigr\rbrace}{L^2} \lesssim \varsigma^{-\frac{\alpha}{2}}\norm{\omega_0^{\frac{1}{2(\alpha-1)}+\frac{a}{2}}\partial_\tau B_{a-1}}{L^2} \\
		+ \varsigma^{-\frac{\alpha}{2}} (1 + \norm{\partial_\tau \xi_x}{L^\infty}) \sum_{j=0}^{a}\mathcal E_{\mrm{ple},{j}}^{1/2}(\xi).
	\end{gathered}
\end{equation}
It remains to estimate $ \partial_\tau B_a $ and $ \partial_\tau B_{a-1} $. From \eqref{eq:405}, one can write 
\begin{equation}
	\label{eq:426}
	\begin{gathered}
		\vert \omega^{\frac{1}{2(\alpha-1)} + \frac{a+1}{2}}\partial_\tau B_a \vert \lesssim  \sum_{{\substack{b_0 + b_1 + b_2 + \cdots + b_r = a,\\ 0 < b_k \leq a-1, k = 0,1,2,\cdots, r,\\b_0 \geq b_k, \forall 1\leq k \leq r}}} 
        \prod_{k=1}^{r} (\omega_0^{\frac{b_k}{2}} \partial_x^{b_k+1}\xi) (\omega_0^{\frac{1}{2(\alpha-1)}+\frac{b_0+1}{2}} \partial_x^{b_0+1}\xi_1)\\
		 + \sum_{{\substack{b_0 + b_1 + b_2 + \cdots + b_r = a,\\ 0 < b_k \leq a-1, k = 0,2,\cdots, r,\\ 0\leq b_1 \leq a-1, \\b_0 \geq b_k, \forall 1\leq k \leq r}}}
        \prod_{k=2}^{r} (\omega_0^{\frac{b_k}{2}}\partial_x^{b_k+1}\xi) (\omega_0^{\frac{b_1}{2}}\partial_x^{b_1 + 1}\xi_1) (\omega_0^{\frac{1}{2(\alpha-1)}+\frac{b_0+1}{2}} \partial_x^{b_0+1}\xi) 
		=: \mathcal N_{a,8,1} + \mathcal N_{a,8,2}.
	\end{gathered}
\end{equation}
Since $ a \leq m -1 $, $ \mathcal N_{a,8,1} $ and $ \mathcal N_{a,8,2} $ can be estimated similarly as in \eqref{eq:411} by the following, thanks to \eqref{eq:418}, 
\begin{equation}
	\label{eq:427}
	\begin{aligned}
		\norm{\mathcal N_{a,8,1}}{L^2} & \lesssim \varepsilon \varsigma^{\alpha/2} \sum_{j=0}^{a-1} \mathcal D_{\mrm{ple},j}^{1/2}(\xi_1), \\
		\norm{\mathcal N_{a,8,2}}{L^2} & \lesssim \varepsilon \sup_{{0\leq b \leq \lfloor \frac{m-1}{2} \rfloor}} \norm{\omega_0^{\frac{b}{2}}\partial_x^{b+1} \xi_1(\tau)}{L^\infty} \sum_{j=0}^{a+1} \mathcal E_{\mrm{ple},j}^{1/2}(\xi).
	\end{aligned}
\end{equation}
Collecting \eqref{eq:423}--\eqref{eq:427} leads to 
\begin{equation}
    \label{eq:428}
    \begin{gathered}
        \mathcal N_{a,8} + \mathcal N_{a,9} \lesssim   \varepsilon \sum_{j=0}^{a} \mathcal D_{\mrm{ple},j}(\xi_1)  +  \varsigma^{-\frac{\alpha}{2}} ( 1 + \sup_{\mathclap{{0\leq b\leq \lfloor \frac{m-1}{2}\rfloor}}}
        \norm{\omega_0^{\frac{b}{2}}\partial_x^{b+1} \xi_1}{L^\infty}) \sum_{j=0}^{a+1} \mathcal E_{\mrm{ple},j}^{1/2}(\xi)  \mathcal D_{\mrm{ple},a}^{1/2} (\xi_1).
    \end{gathered}
\end{equation}

Consequently, substituting \eqref{eq:422} and \eqref{eq:428} into \eqref{eq:421} and applying Young's inequality in the resultant lead to, for $ \varepsilon \in (0,1) $ small enough and $ 0 \leq a \leq m-1 $, 
\begin{equation}
    \label{eq:429}
    \begin{gathered}
        \dfrac{d}{dt} \mathcal E_{\mrm{ple},a}(\xi_1) + \frac{3}{2}\mathcal D_{\mrm{ple},a}(\xi_1) \lesssim \varsigma^{- \alpha } ( 1 + \sup_{\mathclap{{0\leq b\leq \lfloor \frac{m-1}{2}\rfloor}}} 
        \norm{\omega_0^{\frac{b}{2}}\partial_x^{b+1} \xi_1}{L^\infty}^2) \sum_{j=0}^{a+1} \mathcal E_{\mrm{ple},j}(\xi) \\
		+ \varepsilon \sum_{j=0}^{a-1} \mathcal D_{\mrm{ple},j}(\xi_1).
    \end{gathered}
\end{equation}

To conclude, let 
\begin{equation}
    \label{eq:430}
    \begin{aligned}
        \mathfrak E_{\mrm{ple}}(\xi_1) (\tau) & := \sum_{a=0}^{m-1} \mathcal E_{\mrm{ple},a}(\xi_1) (\tau), \\
        \mathfrak D_\mrm{ple}(\xi_1)(\tau) & := \sum_{a=0}^{m-1} \mathcal D_{\mrm{ple},a}(\xi_1) (\tau) \geq \frac{\varsigma'}{\varsigma} \mathfrak E_{\mrm{ple}}(\xi_1)(\tau).
    \end{aligned}
\end{equation}
Then, following the same arguments as in section \ref{subsection:verify_ap-assumption_global_stability} yields that, for $ m $ satisfying 
\begin{equation}
    \label{eq:431}
    \lceil \frac{m-1}{2} \rceil \geq 4 + \frac{1}{\alpha-1} \qquad \text{and} \qquad m \geq 7 + \frac{1}{\alpha-1},
\end{equation}
one has that 
\begin{equation}
    \label{eq:432}
    \sup_{\mathclap{{0\leq b\leq \lfloor \frac{m-1}{2}\rfloor}}} 
    \norm{\omega_0^{\frac{b}{2}}\partial_x^{b+1} \xi_1}{L^\infty} \lesssim \mathfrak E_{\mrm{ple}}^{1/2}(\xi_1).
\end{equation}
Therefore, substituting \eqref{eq:432} in \eqref{eq:429} and summing over $ a = 0,1,\cdots, m-1 $, thanks to \eqref{eq:418} and \eqref{eq:430}, lead to, for $ \varepsilon $ small enough, 
\begin{equation}
    \label{eq:433}
    \dfrac{d}{dt} \mathfrak E_{\mrm{ple}}(\xi_1) + \frac{\varsigma'}{\varsigma} \mathfrak E_\mrm{ple}(\xi_1) \lesssim \varepsilon \varsigma^{-\alpha} ( 1 + \mathfrak E_\mrm{ple}(\xi_1)). 
\end{equation}
Therefore, since $ \alpha > 1 $ and \eqref{expanding-est-002}, one can conclude that 
\begin{equation}
    \label{eq:434}
    \mathfrak E_\mrm{ple}(\xi_1)(\tau) \lesssim \varsigma^{-1} \bigl\lbrack \mathfrak E_\mrm{ple}(\xi_1)(0) + \varepsilon + \varepsilon \sup_{0\leq s \leq \tau} \mathfrak E_\mrm{ple}(\xi_1)(s) \bigr\rbrack.
\end{equation}
In particular, for $ \varepsilon \in (0,1) $ small enough, one has that 
\begin{equation}
    \label{eq:435}
    \sup_{\mathclap{{0\leq b\leq \lfloor \frac{m-1}{2}\rfloor}}} 
    \norm{\omega_0^{\frac{b}{2}}\partial_x^{b+1} \partial_\tau \xi}{L^\infty} \lesssim \mathfrak E_{\mrm{ple}}^{1/2}(\xi_1) \lesssim \varsigma^{-\frac{1}{2}} \bigl\lbrack \mathfrak E_\mrm{ple}^{1/2}(\xi_1)(0) + \varepsilon^{1/2} \bigr\rbrack,
\end{equation}
and
\begin{equation}
    \label{eq:436}
    \lim_{\tau \rightarrow \infty} \vert \partial_x \xi(x,\tau) - \partial_x \xi(x,0) \vert  \leq \lim_{\tau \rightarrow \infty}  \int_0^\tau \norm{\partial_x \partial_\tau \xi(s)}{L^\infty} \,ds < \infty.
\end{equation}
We have shown the following theorem:
\begin{theorem}
    \label{thm:expanding-orbital-stability} Under the same assumption as in Theorem \ref{thm:expanding-full}, provided that \eqref{eq:431} holds, 
    \begin{equation}
        \label{thm-ple-stability-initial}
        \mathfrak E_\mrm{ple}(\partial_\tau \xi)(0) < \infty, 
    \end{equation}
    and \eqref{thm-ple-initial} holds for some $ \varepsilon_e \in (0,1) $ small enough, depending on $ \mathfrak E_\mrm{ple}(\partial_\tau \xi)(0) $, then the unique global solution obtained in Theorem \ref{thm:expanding-full} satisfies \eqref{eq:435} and \eqref{eq:436}. Moreover, directly one has that 
    \begin{equation}
        \label{thm-ple-orbital}
        \partial_x \xi(x,\tau) \overset{\tau\rightarrow\infty}{\rightarrow} \partial_x \xi(x,0) + \int_0^\infty \partial_x \partial_\tau \xi(x,s) \,ds,
    \end{equation}
    uniformly-in-$x$. 
\end{theorem}
\begin{remark}
    \label{rm:orbital-stability}
    From \eqref{eq:expanding-sol-ptbt-1}, one has that 
    \begin{equation}
        \label{eq:437}
        \dfrac{d}{d\tau} \biggl\lbrack  \dfrac{d}{d\tau} \int_{-1}^{1} \rho_0(x) \xi(x,\tau) \,dx + \frac{\varsigma'}{\varsigma} \int_{-1}^{1} \rho_0(x) \xi(x,\tau) \,dx \biggr\rbrack = 0. 
    \end{equation}
    In particular, for initial data with
    \begin{equation}
        \label{eq:438}
         \int_{-1}^{1} \rho_0(x) \partial_\tau \xi(x,0) \,dx = \int_{-1}^{1} \rho_0(x) \xi(x,0) \,dx = 0, 
    \end{equation}
    i.e., zero momentum and center of mass, one has that \eqref{eq:438} holds for all $ \tau \in [0,\infty) $. 
    In particular, there exists $ x_0(\tau) \in (-1,1) $ such that 
    \begin{equation}
        \label{eq:439}
        \xi(x_0(\tau),\tau) = 0,
    \end{equation}
    and thus \eqref{thm-ple-orbital} yields that
    \begin{equation}
        \label{eq:440}
        \begin{gathered}
        \xi(x,\tau) - \biggl( \xi(x,0) - \xi(x_0(\tau),0) + \int_0^\infty \lbrack \partial_\tau \xi(x,s) - \partial_\tau \xi(x_0(\tau),s) \rbrack\,ds\biggr)\\
        = \underbrace{\xi(x_0(\tau),\tau)}_{=0} + \int_{x_0(\tau)}^{x} \biggl( \partial_x \xi (y,\tau) - \lbrack \partial_x \xi(y,0) + \int_0^\infty \partial_x \partial_\tau \xi(y,s) \,ds \rbrack\biggr) \,dy\\ 
        \overset{\tau\rightarrow\infty}{\rightarrow} 0.
        \end{gathered}
    \end{equation}
    We refer to this as the orbital stability of the trajectory. 
\end{remark}

\section{Non-expanding self-similar solution}
\label{sec:non-expanding}

\subsection{The perturbation formulation}
\label{subsec:perturbation-formulation}

We turn our focus to the case of non-expanding flow, i.e., $ \Gamma < 0 $ in \eqref{dd-vis:006}. In particular, we have the following asymptotic behavior of the non-expanding flow:
\begin{proposition}
	\label{prop:asymptotic-non-expanding-flow}
	Consider \eqref{dd-vis:005} with $ \Gamma < 0 $ and $ \alpha > 1 $, where $ \Gamma $ is given in \eqref{dd-vis:006}. Then
	$ \sigma \in C^\infty(0,\infty) $ and for all $ t \in (0,\infty) $,
	\begin{equation}
		\label{non-expanding-002}
		0 < \underline \sigma < \sigma(t) < \overline \sigma < \infty,
	\end{equation}
	for some $ 0 < \underline \sigma < \overline \sigma < \infty $ depending only on initial data, and
	\begin{equation}
		\label{eq:sigma-1-001}
		\lim_{t\rightarrow \infty} \sigma(t) = (-\Gamma)^{-1/\alpha} \in (0,\infty) \qquad \text{and} \qquad \lim_{t\rightarrow \infty} \sigma'(t) = 0.
	\end{equation}
	Moreover, there exists a positive constant $ \mathfrak c_{\alpha, \Gamma} \in (0,\infty) $, depending on $ \alpha $ and $ \Gamma $, such that

	\begin{equation}
		\label{eq:sigma-1-002}
		\vert \sigma'(t) \vert \leq e^{-\mathfrak c_{\alpha, \Gamma}t} \vert \sigma'(0) \vert.
	\end{equation}
\end{proposition}
\begin{proof}
	As mentioned before, from \eqref{dd-vis:005}, one immediately can conclude \eqref{non-expanding-002} and \eqref{eq:sigma-1-001}.
	Meanwhile,
	let $ \sigma_1(t): = \sigma'(t) $.
	Applying $ \frac{d}{dt} $ to \eqref{dd-vis:005} yields that
	\begin{equation}
		\sigma_1'(t) = - \alpha \sigma^{-\alpha-1}(t) \sigma_1(t).
	\end{equation}
	Therefore, one has that
	\begin{equation}
		\vert \sigma_1(t)\vert = \vert e^{-\alpha \int_0^t \sigma^{-\alpha-1}(s) \,ds} \sigma_1(0) \vert \leq e^{-\mathfrak c_{\alpha,\Gamma}t} \vert \sigma'(0) \vert,
	\end{equation}
	for some positive constant $ \mathfrak c_{\alpha,\Gamma} \in (0,\infty) $.
\end{proof}

\smallskip


Consider a solution to system \eqref{sys:plf-lg} of the form
\begin{equation}\label{dd-vis:101}
	\eta(x,t) = x \sigma(t) + \zeta(x,t),
\end{equation}
where $ \sigma (t) $ is as in \eqref{dd-vis:001} and satisfies \eqref{dd-vis:005} with
\begin{equation}
	\label{non-expanding-001}
	\Gamma = \sigma'(0) - \sigma^{-\alpha}(0) < 0.
\end{equation}
In other words, $ \eta_\sigma(x,t) = \sigma(t) x $ represents the self-similar non-expanding flow and $ \zeta = \zeta(x,t) $ represents the perturbation.

Thanks to \eqref{sys:plf-lg}, \eqref{dd-vis:002}, and \eqref{dd-vis:003}, we can write down the following equation for $ \zeta $:
\begin{equation}
	\label{dd-vis:102}
	\begin{gathered}
        \rho_0 \partial_{tt} \zeta
		+ \biggl( \frac{\rho_0^\alpha}{\alpha} \lbrack \frac{1}{(\sigma(t) + \zeta_x)^{\alpha}} - \frac{1}{\sigma^{\alpha}(t)} \rbrack \biggr)_{xt} = 0.
	\end{gathered}
\end{equation}

\subsection{Conservation of momentum, a Poincar\'e type inequality, and the energy functionals}
\label{subsec:poincare}

From \eqref{dd-vis:102}, one can easily verify that
\begin{equation}
	\label{eq:cnsvt-mm-pl}
	\int \rho_0 \dt \zeta (t) \,dx \equiv \int \rho_0 \dt \zeta_{\mrm{in}} \,dx.
\end{equation}
Without loss of generality, we choose the initial data such that
\begin{equation}
	\label{eq:zero-mmt-pl}
	\int \rho_0 \dt \zeta (t) \,dx  \equiv 0 \qquad \forall \ t \geq 0,
\end{equation}
and
\begin{equation}
	\label{eq:zero-mass-center-pl}
	\int \rho_0 \zeta (t) \,dx \equiv \int \rho_0 \zeta_\mrm{in} \,dx = 0 \qquad \forall \ t \geq 0.
\end{equation}

Moreover, we have the following Poincar\'e type inequality:
\begin{lemma}
	\label{lm:poincare}
	For $ u $ satisfying the zero momentum condition
	\begin{equation}
		\int \rho_0 u \,dx = \int \omega_0^{\frac{1}{\alpha - 1}} u \,dx = 0,
	\end{equation}
	it holds that
	\begin{equation}
		\label{ineq:poincare}
		\norm{\omega_0^{\frac{1}{2(\alpha-1)}} u}{L^2} \leq C \norm{\omega_0^{\frac{1}{2(\alpha-1)} + \frac{1}{2}} \partial_x  u}{L^2}
	\end{equation}
	for some constant $ C \in (0,\infty) $.
\end{lemma}
\begin{proof}
	By contradiction, if \eqref{ineq:poincare} does not hold, let $ u_k $ with $ \norm{\omega_0^{\frac{1}{2(\alpha-1)}} u_k}{L^2} = 1 $ such that
	\begin{equation*}
		\norm{\omega_0^{\frac{1}{2(\alpha-1)} + \frac{1}{2}} \partial_x  u_k}{L^2} \leq \frac{1}{k}
	\end{equation*}
	for $ k = 1,2,\cdots $. Then sending $ k \rightarrow \infty $ implies that there exists $ u_\mrm{lim} \in L^2_\mrm{loc} $ such that
	\begin{equation*}
		\norm{\omega_0^{\frac{1}{2(\alpha-1)}} u_\mrm{lim}}{L^2} = 1, \qquad\text{and} \qquad \norm{\omega_0^{\frac{1}{2(\alpha-1)} + \frac{1}{2}} \partial_x  u_\mrm{lim}}{L^2} = 0,
	\end{equation*}
	which is impossible since $ \omega_0 > 0 $.
\end{proof}

To continue, consider $ m \in \mathbb Z $ such That
\begin{equation}
	\label{pl-cnt:m}
	\lceil \frac{m}{2} \rceil \geq 4 + \frac{1}{\alpha-1} \qquad \text{and} \qquad m \geq 6 + \frac{1}{\alpha -1}.
\end{equation}
We introduce the following functionals:
\begin{gather}
	\label{pl-energy-functional}
	\mathcal E_\mrm{pl}(t) := \sum_{a = 0}^{m} \mathcal E_{\mrm{pl},a}(t) \qquad \text{and} \qquad \mathcal D_\mrm{pl}(t) := \sum_{a = 0}^{m} \mathcal D_{\mrm{pl},a}(t), \\
	\intertext{with}
	\label{pl-energy-funcitonal-a}
	\begin{aligned}
		\mathcal E_{\mrm{pl},a}(t) & := \dfrac{1}{2} \norm{\omega_0^{\frac{1}{2(\alpha-1)}+\frac{a}{2}}\partial_x^a \zeta(t)}{L^2}^2 \qquad \text{and} \qquad \\
		\mathcal D_{\mrm{pl},a}(t) & := \frac{1}{2}\sigma^{-\alpha-1} \norm{\omega_0^{\frac{1}{2(\alpha-1)}+\frac{a + 1}{2}}\partial_x^{a+1} \zeta(t)}{L^2}^2            \\ & \qquad  + \frac{1}{2}\bigl( \frac{(\alpha-1) a (a-1)}{2} + \alpha a \bigr) \sigma^{-\alpha-1} \norm{\omega_0^{\frac{1}{2(\alpha-1)}+\frac{a}{2}}\partial_x^a \zeta(t)}{L^2}^2.
	\end{aligned}
\end{gather}

Thus Lemma \ref{lm:poincare} applies. In particular,
thanks to \eqref{eq:zero-mmt-pl}, \eqref{eq:zero-mass-center-pl}, and \eqref{ineq:poincare},
it is easy to verify that there exists $ \mathfrak c_\mrm{pl} \in (0,\infty) $ such that
\begin{equation}
	\label{bounded-ness}
	\mathfrak c_\mrm{pl} \mathcal E_\mrm{pl} \leq \mathcal D_\mrm{pl}.
\end{equation}

\subsection{Energy estimates}
\label{subsec:non-linear-pl-energy-est}

To simplify our presentation, we make the following \textit{a priori} assumption: For some $ \varepsilon \in (0,1) $ small enough,
\begin{equation}
	\label{apasmp:001}
	\sup_{\substack{0\leq b \leq \lfloor \frac{m}{2} \rfloor,\\0 \leq t < \infty}} \norm{\omega_0^{\frac{b}{2}}\partial_x^{b+1}\zeta(t)}{L^\infty} < \varepsilon.
\end{equation}

\smallskip 

We first rewrite the equation as follows, after dividing \eqref{dd-vis:102} with $ \rho_0 $ and using \eqref{def:rho_0}:
\begin{equation}
	\label{eq:200}
	\partial_{tt} \zeta + \frac{1}{\alpha-1} (\omega_0)_x \partial_t \bigl\lbrack(\sigma + \zeta_x)^{-\alpha} - \sigma^{-\alpha} \bigr\rbrack + \frac{1}{\alpha} \omega_0 \partial_x \partial_t \bigl\lbrack (\sigma + \zeta_x)^{-\alpha} - \sigma^{-\alpha} \bigr\rbrack = 0.
\end{equation}
Next, integrating \eqref{eq:200} in $ t $ yields
\begin{equation}
	\label{eq:200-1}
		\partial_{t} \zeta + \frac{1}{\alpha-1} (\omega_0)_x  \bigl\lbrack(\sigma + \zeta_x)^{-\alpha} - \sigma^{-\alpha} \bigr\rbrack + \frac{1}{\alpha} \omega_0 \partial_x \bigl\lbrack (\sigma + \zeta_x)^{-\alpha} - \sigma^{-\alpha} \bigr\rbrack = \mathcal G_0,
\end{equation}
with
\begin{equation}
	\label{eq:200-2}
	\mathcal G_0 := \biggl\lbrace \partial_{t} \zeta + \frac{1}{\alpha-1} (\omega_0)_x  \bigl\lbrack(\sigma + \zeta_x)^{-\alpha} - \sigma^{-\alpha} \bigr\rbrack + \frac{1}{\alpha} \omega_0 \partial_x \bigl\lbrack (\sigma + \zeta_x)^{-\alpha} - \sigma^{-\alpha} \bigr\rbrack \biggr\rbrace_{t = 0},
\end{equation}
depending only on the initial data.

\smallskip

For $ a \in \mathbb N \cup \lbrace 0 \rbrace $, applying $ \partial_x^a $ to \eqref{eq:200-1} yields, thanks to \eqref{lnr:001},
\begin{equation}
	\label{eq:201}
	\begin{gathered}
		\partial_{t} \partial_x^a \zeta
		+ \frac{1}{\alpha} \omega_0 \partial_x^{a+1} \bigl\lbrack(\sigma + \zeta_x)^{-\alpha} - \sigma^{-\alpha} \bigr\rbrack \\ + (\frac{a}{\alpha} + \frac{1}{\alpha-1} ) \omega_{0,x} \partial_x^{a} \bigl\lbrack(\sigma + \zeta_x)^{-\alpha} - \sigma^{-\alpha} \bigr\rbrack \\
		+ \bigl( \frac{(1-\alpha) a(a-1)}{2\alpha} - a \bigr) \partial_x^{a-1} \bigl\lbrack(\sigma + \zeta_x)^{-\alpha} - \sigma^{-\alpha} \bigr\rbrack = \partial_x^a \mathcal G_0.
	\end{gathered}
\end{equation}
Next, multiplying \eqref{eq:201} with $ \omega_0^{\frac{1}{\alpha -1} + a} $ and rearranging the resultant lead to
\begin{equation}
	\label{eq:202}
	\begin{gathered}
		\omega_0^{\frac{1}{\alpha - 1} + a} \partial_{t} \partial_x^a \zeta + \frac{1}{\alpha} \biggl( \omega_0^{\frac{1}{\alpha-1}+a+1} \partial_x^a  \lbrack (\sigma + \zeta_x)^{-\alpha} - \sigma^{-\alpha} \rbrack \biggr)_x \\
		+ \bigl( \frac{(1-\alpha) a(a-1)}{2\alpha} - a \bigr) \omega_0^{\frac{1}{\alpha-1}+a} \partial_x^{a-1} \bigl\lbrack(\sigma + \zeta_x)^{-\alpha} - \sigma^{-\alpha} \bigr\rbrack = \omega_0^{\frac{1}{\alpha-1}+a} \partial_x^a \mathcal G_0.
	\end{gathered}
\end{equation}
Taking the $ L^2 $-inner product of \eqref{eq:202} with $ \partial_x^a \zeta $ and applying integration by parts yield
\begin{equation}
	\label{eq:203}
	\begin{gathered}
		\frac{1}{2} \dfrac{d}{dt} \norm{\omega_0^{\frac{1}{2(\alpha-1)}+\frac{a}{2}} \partial_x^a \zeta}{L^2}^2 + \int \omega_0^{\frac{1}{\alpha-1} + a + 1} \partial_x^a  \lbrack \frac{\sigma^{-\alpha} - (\sigma+\zeta_x)^{-\alpha} }{\alpha} \rbrack \partial_{x}^{a+1}  \zeta \,dx \\
		+ \bigl( \frac{(\alpha-1) a (a-1)}{2} + \alpha a \bigr) \int \omega_0^{\frac{1}{\alpha-1} + a} \partial_x^{a-1}  \lbrack \frac{\sigma^{-\alpha} - (\sigma+\zeta_x)^{-\alpha}}{\alpha} \rbrack \partial_x^a  \zeta\,dx \\
		= \int \omega_0^{\frac{1}{\alpha-1}+a} \partial_x^a \mathcal G_0 \partial_x^a \zeta \,dx.
	\end{gathered}
\end{equation}
Direct calculation shows that
\begin{equation}
	\label{eq:204}
	\begin{aligned}
		 & \partial_x^a \lbrack \frac{\sigma^{-\alpha} - (\sigma+\zeta_x)^{-\alpha}}{\alpha} \rbrack  = (\sigma + \zeta_x)^{-\alpha-1} \partial_x^{a+1} \zeta       \\
		 & \qquad + \sum_{\substack{j=1,2,\cdots,a-1,\\1\leq r \leq j}}\sum_{\substack{b_1 + b_2 + \cdots + b_r = j,\\
		b_1, b_2, \cdots, b_r > 0}} C_{\alpha,j,b_1,b_2,\cdots, b_r} (\sigma+\zeta_x)^{-\alpha-1-r} \prod_{k=1}^r \partial_x^{b_k+1} \zeta \partial_x^{a-j+1} \zeta \\
		 & =: (\sigma + \zeta_x)^{-\alpha -1}\partial_x^{a+1} \zeta -  A_{a}.
	\end{aligned}
\end{equation}
With similar notations and calculation, we write
\begin{equation}
	\label{eq:205}
	\partial_x^{a-1} \lbrack \frac{\sigma^{-\alpha} - (\sigma+\zeta_x)^{-\alpha}}{\alpha} \rbrack =: (\sigma + \zeta_x)^{-\alpha-1} \partial_x^a \zeta - A_{a-1}.
\end{equation}
Thus one can rewrite \eqref{eq:203} as follows, recalling \eqref{pl-energy-funcitonal-a},
\begin{equation}
	\label{eq:206}
	\begin{gathered}
		\dfrac{d}{dt} \mathcal E_{\mrm{pl},a} + 2 \mathcal D_{\mrm{pl},a}
		= \int \lbrack \sigma^{-\alpha-1} - (\sigma+\zeta_x)^{-\alpha-1}  \rbrack \omega_0^{\frac{1}{\alpha-1}+a+1} \vert \partial_x^{a+1}  \zeta\vert^2 \,dx \\
		+ \bigl( \frac{(\alpha-1) a (a-1)}{2} + \alpha a \bigr) \int \lbrack \sigma^{-\alpha-1} - (\sigma + \zeta_x)^{-\alpha-1} \rbrack \omega_0^{\frac{1}{\alpha-1} + a}\vert \partial_x^{a} \zeta \vert^2 \,dx \\
		+ \int \omega_0^{\frac{1}{\alpha -1 } + a + 1} A_{a} \partial_x^{a+1}  \zeta\,dx
		+ \bigl( \frac{(\alpha-1) a (a-1)}{2} + \alpha a \bigr) \int \omega_0^{\frac{1}{\alpha-1} + a} A_{a-1} \partial_x^a  \zeta\,dx \\
		+ \int \omega_0^{\frac{1}{\alpha-1}+a} \partial_x^a \mathcal G_0 \partial_x^a \zeta \,dx =: \sum_{j=1}^{5}N_{a,j}.
	\end{gathered}
\end{equation}
On the right hand side, $ N_{a, 1} $, $ N_{a,2} $, and $ N_{a,5} $ can be directly estimated by
\begin{equation}
	\label{eq:207}
	N_{a,1} + N_{a,2} \lesssim \norm{\zeta_x}{L^\infty} \mathcal D_{\mrm{pl},a} \lesssim \varepsilon \mathcal D_{\mrm{pl},a}, \quad N_{a,5} \lesssim \norm{\omega_0^{\frac{1}{2(\alpha-1)}+\frac{a}{2}}\partial_x^a \mathcal G_0}{L^2} \mathcal D_{\mrm{pl},a}^{1/2},
\end{equation}
thanks to \eqref{apasmp:001}.
Moreover, applying H\"older's inequality in $ N_{a,3} $ and $ N_{a,4} $ leads to
\begin{equation}
	\label{eq:208}
	N_{a,3} + N_{a,4} \lesssim \bigl( \norm{\omega_0^{\frac{1}{2(\alpha-1)} + \frac{a+1}{2}}A_{a}}{L^2}+a \norm{\omega_0^{\frac{1}{2(\alpha-1)} + \frac{a}{2}}A_{a-1}}{L^2} \bigr) \mathcal D_{\mrm{pl},a}^{1/2}.
\end{equation}

\smallskip

What remains is to estimate $ A_{a} $ and $ A_{a-1} $. From \eqref{eq:204}, one notices that
\begin{equation}
	\label{eq:210}
	\begin{aligned}
		 & \vert \omega_0^{\frac{1}{2(\alpha-1)} + \frac{a+1}{2}} A_{a} \vert  \lesssim \sum_{\substack{b_0 + b_1 + \cdots + b_r = a, \\ 0 < b_k \leq a-1, \ k = 0,1,2,\cdots, r, 
		\\ b_0 \geq b_k, \forall 1 \leq k \leq r }
		} \prod_{k=1}^{r} \vert \omega_0^{\frac{b_k}{2}} \partial_x^{b_k+1} \zeta \vert \ \vert \omega_0^{\frac{1}{2(\alpha-1)} + \frac{b_0 + 1}{2}}\partial_{x}^{b_0 + 1} \zeta \vert.
	\end{aligned}
\end{equation}
Hence one has that,
\begin{equation}
	\label{eq:211}
	\begin{aligned}
		 & \norm{\omega_0^{\frac{1}{2(\alpha-1)} + \frac{a+1}{2}} A_{a}}{L^2} \lesssim \sum_{                                                                                                                                                                             
		\substack{\cdots                                                                                                                                                                                                                                                    \\ b_0 \geq b_k, \forall 1 \leq k \leq r }
		} \prod_{k=1}^{r} \norm{\omega_0^{\frac{b_k}{2}} \partial_x^{b_k+1} \zeta}{L^\infty} \norm{\omega_0^{\frac{1}{2(\alpha-1)} + \frac{b_0 + 1}{2}}\partial_{x}^{b_0 + 1} \zeta}{L^2}.
	\end{aligned}
\end{equation}
Since $ b_0 \geq b_k $ for all $ \forall\ 1 \leq k \leq r $, one has that
\begin{equation}
	\label{eq:212}
	\max_{1\leq k \leq r} b_k \leq \lfloor \frac{a}{2} \rfloor \leq \lfloor \frac{m}{2} \rfloor.
\end{equation}
Therefore, thanks to \eqref{apasmp:001}, one has that
\begin{equation}
	\label{eq:213}
	\norm{\omega_0^{\frac{1}{2(\alpha-1)} + \frac{a+1}{2}} A_{a}}{L^2} \lesssim \varepsilon \mathcal D_\mrm{pl}^{1/2}.
\end{equation}
The estimate $ A_{a-1} $ is exactly the same.


\smallskip

To conclude, after summing over $ a \in \lbrace 0,1,\cdots, m\rbrace $ in \eqref{eq:206}, thanks to \eqref{eq:207}--\eqref{eq:213}, one can conclude that
there exists $ \varepsilon_\mrm{pl} \in (0,1) $ small enough, such that for all $ \varepsilon \in (0,\varepsilon_\mrm{pl}) $, thanks to \eqref{bounded-ness}, one has that
\begin{equation}
	\label{eq:219}
	\dfrac{d}{dt} \mathcal E_\mrm{pl}(t) + \frac{\mathfrak c_\mrm{pl}}{2} \mathcal E_\mrm{pl} (t) + \frac{1}{2} \mathcal D_\mrm{pl}(t) \leq \dfrac{d}{dt} \mathcal E_\mrm{pl}(t) + \mathcal D_\mrm{pl}(t) \leq \mathfrak G_m,
\end{equation}
where
\begin{equation}
	\label{eq:218-1}
	\mathfrak G_m \lesssim \sum_{a=0}^{m} \norm{\omega_0^{\frac{1}{2(\alpha-1)}+\frac{a}{2}}\partial_x^a \mathcal G_0}{L^2}^2.
\end{equation}

Therefore, we have shown the following:
\begin{proposition}
	\label{prop:energy-pl}
	Under the \textit{a priori} assumption \eqref{apasmp:001}, there exists $ \varepsilon_\mrm{pl} \in (0,1) $ small enough, such that for all $ \varepsilon \in (0,\varepsilon_\mrm{pl}) $, any solution to \eqref{dd-vis:102} will satisfy
	\begin{equation}
		\label{propest:pl-boundedness}
		\sup_{0\leq t < T}  \mathcal E_\mrm{pl}(t) + \frac{1}{2}e^{ - \frac{\mathfrak c_\mrm{pl}}{2}T}\int_0^T e^{\frac{\mathfrak c_\mrm{pl}}{2}t} \mathcal D_\mrm{pl}(t) \,dt \leq \mathcal E_\mrm{pl}(0) + \frac{2}{\mathfrak c_\mrm{pl}} \mathfrak G_m,
	\end{equation}
	for $ \forall \ T \in (0,\infty) $.
\end{proposition}

\subsection{Closing the \textit{a priori} assumption}
\label{subsec:closing-assumption-pl}

In this section, our goal is to verify the \textit{a priori} assumption \eqref{apasmp:001}.

\smallskip

For $ 2 \leq b \leq \lfloor \frac{m}{2} \rfloor $, applying the Sobolev embedding $ H^1 \hookrightarrow L^\infty $ yields
\begin{equation}
	\label{hardy:101}
	\norm{\omega_0^{\frac{b}{2}} \partial_x^{b+1} \zeta }{L^\infty} \lesssim \norm{\omega_0^{\frac{b}{2}} \partial_x^{b+2} \zeta }{L^2} + \norm{\omega_0^{\frac{b}{2}-1} \partial_x^{b+1} \zeta }{L^2}.
\end{equation}
Thus applying Hardy's inequality repeatedly implies that
\begin{equation}
	\label{hardy:102}
	\begin{aligned}
		\norm{\omega_0^{\frac{b}{2}} \partial_x^{b+1} \zeta }{L^\infty} \lesssim \sum_{k=0}^{m - b - 1} \norm{\omega_0^{m - \frac{b}{2} -2} \partial_{x}^{b+1 + k} \zeta}{L^2} \lesssim \mathcal E_{\mrm{pl}}^{1/2},
	\end{aligned}
\end{equation}
provided that for $ 2 \leq b \leq \lfloor \frac{m}{2} \rfloor $,
\begin{equation}
	\label{pl-cnt:m-001}
	m - \frac{b}{2} - 2 \geq \frac{1}{2(\alpha-1)} + \frac{m}{2}, \qquad \text{or equivalently,}  \qquad \lceil \frac{m}{2} \rceil \geq 4 + \frac{1}{\alpha-1}.
\end{equation}

Meanwhile, for $ b = 0, 1 $, similarly we have, thanks to $ H^1 \hookrightarrow L^\infty $,
\begin{equation}
	\label{hardy:104}
	\norm{\omega_0^\frac{b}{2} \partial_x^{b+1} \zeta}{L^\infty} \lesssim \norm{\partial_x^{b+1} \zeta}{L^\infty} \lesssim \norm{\partial_x^{b+2} \zeta}{L^2} + \norm{\partial_x^{b+1} \zeta}{L^2}.
\end{equation}
Then applying Hardy's inequality repeatedly implies that
\begin{equation}
	\label{hardy:105}
	\norm{\omega_0^\frac{b}{2} \partial_x^{b+1} \zeta}{L^\infty} \lesssim \sum_{k=0}^{m-b-2}( \norm{\omega_0^{m-b-2} \partial_x^{b+2+k} \zeta}{L^2} + \norm{\omega_0^{m-b-2}\partial_x^{b+1+k}  \zeta }{L^2}) \lesssim \mathcal E_\mrm{pl}^{1/2},
\end{equation}
provided that for $ b = 0,1 $,
\begin{equation}
	\label{hardy:106}
	m - b - 2 \geq \frac{1}{2(\alpha-1)} + \frac{m}{2}, \qquad \text{or equivalently}, \qquad m \geq 6 + \frac{1}{\alpha -1}.
\end{equation}

\smallskip

Therefore, one can immediately obtain the following theorem through continuity arguments together with Proposition \ref{prop:energy-pl}:

\begin{theorem}
	\label{thm:a-priori-est-pl}
	There exists $ \varepsilon_\mrm{pl} \in (0,1) $ small enough, such that for all $ \varepsilon \in (0,\varepsilon_\mrm{pl}) $, there exists a unique global solution $ \zeta $ to \eqref{dd-vis:102} satisfying
	\begin{equation}
		\label{propest:pl-solution}
		\sup_{0\leq t < \infty} \mathcal E_\mrm{pl}(t) < C_m \varepsilon^2,
	\end{equation}
	for some $ C_m \in (0,\infty) $, independent of the initial data, 
	provided that
	\begin{equation}
		\label{propest:initial}
		\mathcal E_\mrm{pl}(0) + \frac{2}{\mathfrak c_\mrm{pl}} \mathfrak G_m < C_m \varepsilon^2.
	\end{equation}
	Moreover, the inequality \eqref{apasmp:001} holds, i.e.,
	\begin{equation*}
		\tag{\ref{apasmp:001}}
		\sup_{\substack{0\leq b \leq \lfloor \frac{m}{2} \rfloor,\\0 \leq t < \infty}} \norm{\omega_0^{\frac{b}{2}}\partial_x^{b+1}\zeta (t)}{L^\infty} < \varepsilon < 1.
	\end{equation*}
\end{theorem}
\begin{proof}
	What is left is the local well-posedness theory of \eqref{dd-vis:102}. However, this is immediate from Proposition \ref{prop:lw}, below in section \ref{subsec:well-posed-pl}. 
\end{proof}

\subsection{Orbital stability of non-expanding solutions}
\label{subsec:orbital-non-expanding}

Repeating the same arguments as in section \ref{subsection:orbital_ple}, one can arrive at the following orbital stability:
\begin{theorem}
	\label{thm:orbital-stability-pl}
	Under the same assumption as in Theorem \ref{thm:a-priori-est-pl}, provided that \eqref{eq:431} holds, 
	\begin{equation}
		\label{thm-pl-stability}
		\sum_{a=0}^{m-1} \norm{\omega_0^{\frac{1}{2(\alpha-1)}+\frac{a}{2}}\partial_x^a \partial_t \zeta(0)}{L^2}^2 < \infty,
	\end{equation}
	and \eqref{propest:initial} holds for some $ \varepsilon < \varepsilon_\mrm{pl} $ small enough, then the unique global solution obtained in Theorem \ref{thm:a-priori-est-pl} satisfies 
	\begin{equation}
		\label{thm-pl-sbly-002}
		\sup_{0\leq b \leq \lfloor \frac{m-1}{2}\rfloor} \norm{\omega_0^{\frac{b}{2}}\partial_x^{b+1} \partial_t \zeta}{L^\infty} \lesssim e^{-\mathfrak c t}, 
	\end{equation}
	and 
	\begin{equation}
		\label{thm-pl-sbly-003}
		\lim_{t\rightarrow \infty} \vert \partial_x \zeta(x,t) - \partial_x \zeta(x,0) \vert \leq \lim_{t \rightarrow \infty} \int_0^t \norm{\partial_x\partial_t \zeta(s)}{L^\infty} \,ds < \infty,
	\end{equation}
	for some $ \mathfrak c \in (0,\infty) $. 
\end{theorem}

\section{Well-posedness of system \eqref{sys:plf-lg}}
\label{subsec:well-posed-pl}

\begin{proposition}
	\label{prop:lw}
	For $ m $ satisfying \eqref{pl-cnt:m}, system \eqref{sys:plf-lg} admits a unique local strong solution $ (\eta, v)$, satisfying 
	\begin{equation}
		\label{prop-lw-est}
		\begin{gathered}
		\sup_{0\leq t \leq T_\mrm{loc}} \sum_{a=0}^{m}\norm{\omega_0^{\frac{1}{2(\alpha-1)} + \frac{a}{2}} \partial_x^a v (t) }{L^2}^2 + \sum_{a=0}^{m} \int_0^{T_\mrm{loc}} \norm{\omega_0^{\frac{1}{2(\alpha-1)}+\frac{a+1}{2}}\partial_x^{a+1} v(t)}{L^2}^2 \,dt\\
		 \leq C <\infty 
	\end{gathered}
	\end{equation}
	for some $ T_\mrm{loc}, C \in (0,\infty) $, depending only on initial data.
\end{proposition}

We introduce the following iteration:
Let $ (\eta^{(0)}(x,t), v^{(0)}(x,t)) := (x, v(0)) $, for $ x \in (-1,1) $ and $ t \in (0,T) $ for some $ T \in \mathbb R $ to be determined. For any $ k \geq 1 $, $ (\eta^{(k)}, v^{(k)}) $ are solutions to the linear system
\begin{subequations}
	\label{lw-pl:001}
	\begin{gather}
		\rho_0 \dt v^{(k)} - \bigl( \dfrac{\rho_0^\alpha v_x^{(k)}}{(\eta_x^{(k-1)})^{\alpha+1}}\bigr)_x = 0, \label{lw-pl:001-1}  \\
		\dt \eta^{(k)} = v^{(k-1)}, \label{lw-pl:001-2} \\
		\text{with} \qquad
		(\eta^{(k)}(0), v^{(k)}(0)) = (x,v(0)). \label{lw-pl:001-3}
	\end{gather}
\end{subequations}

System \eqref{lw-pl:001} can be solved by either the Galerkin scheme or direct discretizations. Meanwhile, notice that \eqref{lw-pl:001-1} has the exact same structure as \eqref{eq:200-1}--\eqref{eq:202}. Thus the estimate in section \ref{sec:non-expanding} can be applied directly to $ v^{(k)} $. In addition, $ \eta^{(k)} $ can be calculated by integrating \eqref{lw-pl:001-2}. Thus, following some tedious but dirct calculation, one can check that for $ T \in (0,\infty) $ small enough, but independent of $ k $, the sequence $ \lbrace (\eta^{(k)}, v^{(k)}) \rbrace_{k=0,1,\cdots} $ is a Cauchy sequence with
\begin{gather}
	\label{lw-pl:002}
	\sup_{0\leq t \leq T} \mathcal E(v^{(k)}(t)) \leq 2 \mathcal E(v(0)), \\
	\label{lw-pl:003}
	\sup_{0\leq t \leq T} \mathcal E(v^{(k)}(t) - v^{(k-1)}(t)) \leq \frac{1}{2} \sup_{0\leq t \leq T} \mathcal E(v^{(k-1)}(t) - v^{(k-2)}(t)),
\end{gather}
where, for $ m $ as in \eqref{pl-cnt:m},
\begin{equation}
	\label{def:lw-pl-energy}
	\mathcal E(v(t)) := \sum_{a=0}^{m}\norm{\omega_0^{\frac{1}{2(\alpha-1)} + \frac{a}{2}} \partial_x^a v (t) }{L^2}^2 + \sum_{a=0}^{m} \int_0^t \norm{\omega_0^{\frac{1}{2(\alpha-1)}+\frac{a+1}{2}}\partial_x^{a+1} v(s)}{L^2}^2 \,ds.
\end{equation}
Thus, passing $ k \rightarrow \infty $, i.e., $ (\eta, v):= \lim_{k\rightarrow \infty} (\eta^{(k)},v^{(k)}) $ in the suitable topology, leads to the local well-posedness of the smooth solution to system \eqref{sys:plf-lg}.

\section*{Data usage statement}
No data is available for this manuscript. 

\section*{AI statement}
None of the preparation, writing, and finishing of this paper involves the usage of artificial intelligence (AI). 

\bibliographystyle{plain}
\bibliography{references.bib}

@article{siderisSpreadingFreeBoundary2014,
	title = {Spreading of the free boundary of an ideal fluid in a vacuum},
	volume = {257},
	issn = {0022-0396},
	url = {https://www.sciencedirect.com/science/article/pii/S0022039614001156},
	doi = {10.1016/j.jde.2014.03.006},
	number = {1},
	urldate = {2026-11-30},
	journal = {Journal of Differential Equations},
	author = {Sideris, Thomas C.},
	month = jul,
	year = {2014},
	pages = {1--14},
}

@article{serreExpansionCompressibleGas2015,
	title = {Expansion of a compressible gas in vacuum},
	volume = {10},
	issn = {2304-7909,2304-7895},
	number = {4},
	journal = {Bulletin of the Institute of Mathematics. Academia Sinica. New Series},
	author = {Serre, Denis},
	year = {2015},
	mrnumber = {3467576},
	pages = {695--716},
}

@article{zengGlobalExistenceAsymptotic2026,
	title = {Global {Existence} and {Asymptotic} {Equivalence} to {Barenblatt}-{Type} {Solutions} for the {Physical} {Vacuum} {Free} {Boundary} {Problem} of {Damped} {Compressible} {Euler} {Equations} in {M}-{D}},
	volume = {250},
	issn = {1432-0673},
	url = {https://doi.org/10.1007/s00205-026-02206-3},
	doi = {10.1007/s00205-026-02206-3},
	language = {en},
	number = {3},
	urldate = {2026-11-29},
	journal = {Archive for Rational Mechanics and Analysis},
	author = {Zeng, Huihui},
	month = may,
	year = {2026},
	pages = {36},
}

@article{hadzicExpandingLargeGlobal2018,
	title = {Expanding large global solutions of the equations of compressible fluid mechanics},
	volume = {214},
	issn = {1432-1297},
	url = {https://doi.org/10.1007/s00222-018-0821-1},
	doi = {10.1007/s00222-018-0821-1},
	language = {en},
	number = {3},
	urldate = {2026-11-29},
	journal = {Inventiones mathematicae},
	author = {Hadžić, Mahir and Jang, Juhi},
	month = dec,
	year = {2018},
	pages = {1205--1266},
}

@misc{hadzicExpandingLargeGlobal2017,
	title = {Expanding large global solutions of the equations of compressible fluid mechanics},
	url = {http://arxiv.org/abs/1610.01666},
	doi = {10.48550/arXiv.1610.01666},
	urldate = {2026-11-29},
	publisher = {arXiv},
	author = {Hadzic, Mahir and Jang, Juhi},
	month = feb,
	year = {2017},
	note = {arXiv:1610.01666 [math.AP]},
}

@misc{huExpandingSolutionsCompressible2026a,
	title = {Expanding solutions to the compressible {Navier}-{Stokes} equations with degenerate viscosities in spherical symmetry: global existence and inviscid limit},
	shorttitle = {Expanding solutions to the compressible {Navier}-{Stokes} equations with degenerate viscosities in spherical symmetry},
	url = {http://arxiv.org/abs/2608.25394},
	doi = {10.48550/arXiv.2608.25394},
	urldate = {2026-11-28},
	publisher = {arXiv},
	author = {Hu, Shuying and Xin, Zhouping and Yuan, Yuan},
	month = aug,
	year = {2026},
	note = {arXiv:2608.25394 [math.AP]},
}

@article{liuViscousPressurelessFlows2027,
	title = {Viscous pressureless flows with free boundary in one space dimension: {The} constant viscosity case},
	volume = {565},
	issn = {0022-247X},
	shorttitle = {Viscous pressureless flows with free boundary in one space dimension},
	url = {https://www.sciencedirect.com/science/article/pii/S0022247X26005457},
	doi = {10.1016/j.jmaa.2026.130933},
	number = {1},
	urldate = {2026-07-14},
	journal = {Journal of Mathematical Analysis and Applications},
	author = {Liu, Xin},
	month = jan,
	year = {2027},
	pages = {130933},
}

@misc{chenGlobalWellPosednessVacuum2026,
	title = {Global {Well}-{Posedness} of the {Vacuum} {Free} {Boundary} {Problem} for the {Degenerate} {Compressible} {Navier}-{Stokes} {Equations} {With} {Large} {Data} of {Spherical} {Symmetry}},
	url = {http://arxiv.org/abs/2601.06620},
	doi = {10.48550/arXiv.2601.06620},
	urldate = {2026-01-14},
	publisher = {arXiv},
	author = {Chen, Gui-Qiang G. and Zhang, Jiawen and Zhu, Shengguo},
	month = jan,
	year = {2026},
	note = {arXiv:2601.06620 [math]},
}

@misc{zatorskaRecentAdvancesAnalysis2025,
	title = {Recent advances in the analysis of the dissipative {Aw}-{Rascle} system},
	url = {http://arxiv.org/abs/2502.15474},
	doi = {10.48550/arXiv.2502.15474},
	urldate = {2025-04-04},
	publisher = {arXiv},
	author = {Zatorska, Ewelina},
	month = feb,
	year = {2025},
	note = {arXiv:2502.15474 [math]},
}

@article{zeldovichGravitationalInstabilityApproximate1970,
	title = {Gravitational instability: {An} approximate theory for large density perturbations.},
	volume = {5},
	issn = {0004-6361},
	shorttitle = {Gravitational instability},
	url = {https://ui.adsabs.harvard.edu/abs/1970A&A.....5...84Z},
	urldate = {2025-04-02},
	journal = {Astronomy and Astrophysics},
	author = {Zel'dovich, Ya. B.},
	month = mar,
	year = {1970},
	note = {ADS Bibcode: 1970A\&A.....5...84Z},
	pages = {84--89},
}

@article{vergassolaBurgersEquationDevils1994,
	title = {Burgers' equation, {Devil}'s staircases and the mass distribution for large-scale structures.},
	volume = {289},
	issn = {0004-6361},
	url = {https://ui.adsabs.harvard.edu/abs/1994A&A...289..325V},
	urldate = {2025-04-02},
	journal = {Astronomy and Astrophysics},
	author = {Vergassola, M. and Dubrulle, B. and Frisch, U. and Noullez, A.},
	month = sep,
	year = {1994},
	note = {ADS Bibcode: 1994A\&A...289..325V},
	pages = {325--356},
}

@incollection{bouchutZeroPressureGas1994,
	series = {Series on {Advances} in {Mathematics} for {Applied} {Sciences}},
	title = {On zero pressure gas dynamics},
	volume = {Volume 22},
	isbn = {978-981-02-1671-9},
	url = {https://www.worldscientific.com/doi/10.1142/9789814354165_0006},
	doi = {10.1142/9789814354165_0006},
	number = {Volume 22},
	urldate = {2025-03-28},
	booktitle = {Advances in {Kinetic} {Theory} and {Computing}: {Selected} {Papers}},
	publisher = {WORLD SCIENTIFIC},
	author = {Bouchut, F.},
	month = sep,
	year = {1994},
	pages = {171--190},
}

@article{brenierStickyParticlesScalar1998,
	title = {Sticky {Particles} and {Scalar} {Conservation} {Laws}},
	volume = {35},
	issn = {0036-1429},
	url = {https://epubs.siam.org/doi/10.1137/S0036142997317353},
	doi = {10.1137/S0036142997317353},
	number = {6},
	urldate = {2025-03-28},
	journal = {SIAM Journal on Numerical Analysis},
	publisher = {Society for Industrial and Applied Mathematics},
	author = {Brenier, Yann and Grenier, Emmanuel},
	month = jan,
	year = {1998},
	pages = {2317--2328},
}

@article{siderisGlobalExistenceAsymptotic2017,
	title = {Global {Existence} and {Asymptotic} {Behavior} of {Affine} {Motion} of {3D} {Ideal} {Fluids} {Surrounded} by {Vacuum}},
	volume = {225},
	issn = {0003-9527, 1432-0673},
	url = {http://link.springer.com/10.1007/s00205-017-1106-3},
	doi = {10.1007/s00205-017-1106-3},
	language = {en},
	number = {1},
	urldate = {2022-09-23},
	journal = {Archive for Rational Mechanics and Analysis},
	author = {Sideris, Thomas C.},
	month = jul,
	year = {2017},
	pages = {141--176},
}

@article{hadvzicExpandingLargeGlobal2018,
	title = {Expanding large global solutions of the equations of compressible fluid mechanics},
	volume = {214},
	issn = {0020-9910, 1432-1297},
	url = {http://link.springer.com/10.1007/s00222-018-0821-1},
	doi = {10.1007/s00222-018-0821-1},
	language = {en},
	number = {3},
	urldate = {2022-09-23},
	journal = {Inventiones mathematicae},
	author = {Had{\textbackslash}v\{z\}i{\textbackslash}'\{c\}, Mahir and Jang, Juhi},
	month = dec,
	year = {2018},
	pages = {1205--1266},
}

@article{shkollerGlobalExistenceNearAffine2019,
	title = {Global {Existence} of {Near}-{Affine} {Solutions} to the {Compressible} {Euler} {Equations}},
	volume = {234},
	issn = {0003-9527, 1432-0673},
	url = {http://link.springer.com/10.1007/s00205-019-01387-4},
	doi = {10.1007/s00205-019-01387-4},
	language = {en},
	number = {1},
	urldate = {2022-09-23},
	journal = {Archive for Rational Mechanics and Analysis},
	author = {Shkoller, Steve and Sideris, Thomas C.},
	month = oct,
	year = {2019},
	pages = {115--180},
}

@article{zengAlmostGlobalSolutions2021,
	title = {Almost {Global} {Solutions} to the {Three}-{Dimensional} {Isentropic} {Inviscid} {Flows} with {Damping} in a {Physical} {Vacuum} {Around} {Barenlatt} {Solutions}},
	volume = {239},
	issn = {0003-9527, 1432-0673},
	url = {https://link.springer.com/10.1007/s00205-020-01581-9},
	doi = {10.1007/s00205-020-01581-9},
	language = {en},
	number = {1},
	urldate = {2022-09-23},
	journal = {Archive for Rational Mechanics and Analysis},
	author = {Zeng, Huihui},
	month = jan,
	year = {2021},
	pages = {553--597},
}

@article{ZengHH2015a,
	title = {Global {Existence} of {Smooth} {Solutions} and {Convergence} to {Barenblatt} {Solutions} for the {Physical} {Vacuum} {Free} {Boundary} {Problem} of {Compressible} {Euler} {Equations} with {Damping}},
	issn = {00103640},
	url = {http://doi.wiley.com/10.1002/cpa.21562},
	doi = {10.1002/cpa.21562},
	urldate = {2015-01-01},
	journal = {Communications on Pure and Applied Mathematics},
	author = {Luo, Tao and Zeng, Huihui},
	month = jan,
	year = {2014},
	note = {arXiv: 1407.6111
Genre: Analysis of PDEs},
}

\end{document}